\documentclass[12pt]{amsart}
\usepackage[margin=1in]{geometry}
\usepackage{amsmath,amssymb,mathtools}
\usepackage[T1]{fontenc}
\usepackage{lmodern}
\usepackage{xcolor}
\usepackage[expansion=false]{microtype}
\usepackage[hidelinks]{hyperref}
\hypersetup{pdftitle={Positive defect for entire functions with a
prescribed Laguerre-Polya real part}, pdfauthor={David A. Cardon}}

\theoremstyle{plain}
\newtheorem{theorem}{Theorem}[section]
\newtheorem{proposition}[theorem]{Proposition}
\newtheorem{corollary}[theorem]{Corollary}
\newtheorem{lemma}[theorem]{Lemma}
\theoremstyle{definition}
\newtheorem{definition}[theorem]{Definition}
\newtheorem{question}[theorem]{Question}
\newtheorem{example}[theorem]{Example}
\newtheorem*{problem}{Problem}
\theoremstyle{remark}

\numberwithin{equation}{section}
\newcommand{\R}{\mathbb{R}}
\newcommand{\Z}{\mathbb{Z}}
\newcommand{\C}{\mathbb{C}}
\newcommand{\E}{\mathcal{E}}
\newcommand{\LP}{\mathcal{LP}} 
\newcommand{\Hclass}{\mathcal{H}} 
\newcommand{\PW}{\mathcal{PW}} 
\DeclareMathOperator{\re}{Re}
\DeclareMathOperator{\im}{Im}

\begin{document}

\title[Positive defect]{Positive defect for entire functions with a
prescribed Laguerre-P\'olya real part}
\author{David A. Cardon}
\address{Department of Mathematics, Brigham Young University, Provo, UT
84602}
\email{cardon@mathematics.byu.edu}
\date{January 3, 2027}

\begin{abstract}
Let $\mathcal{H}$ denote the class of nonzero entire functions that are
uniform limits on compact sets of polynomials whose zeros lie in the
closed upper half-plane. Given $P$ in the Laguerre-P\'olya class, we study
the largest $\lambda$ for which $e^{-i\lambda z}(P(z) + iQ(z))$ belongs to
$\mathcal{H}$ for some real entire function $Q$. This maximum depends only
on the distinct zeros of $P$. It is positive if and only if the lengths of
the real intervals without zeros of $P$ have finite supremum $L_{P}$. In
that case it lies between $\pi/(2L_{P})$ and $\pi/L_{P}$, and both bounds
are sharp. For periodic zero sets we find the maximum by a finite
procedure. These results tell us when a question of Br\"and\'en and Chasse
about differential operators has a solution. If the maximum is
$\lambda > 0$ and $e^{-\beta^{2}z^{2}/2}$ is the Gaussian factor of $P$,
then for every $r \geq 0$ the differential operator $P(D)$, where
$D = d/dz$, takes real polynomials with zeros in
$|\operatorname{Im} z| \leq r$ to polynomials that vanish identically or
have their zeros in
$|\operatorname{Im} z| \leq \sqrt{\max\{r^{2} - \beta^{2} - \lambda^{2}, 0\}}$.
We also show that twice the maximum, when it is positive, is the largest
bandwidth for exact quadrature with nonnegative weights at the zeros of
$P$. The weights at this bandwidth determine all maximizing functions $Q$
and give a sampling identity.
\end{abstract}

\maketitle

\tableofcontents

\section{Introduction} \label{sec:intro}

In this paper we study a class $\Hclass$ of entire functions whose zeros
lie in the closed upper half-plane. A function in $\Hclass$ is determined
by its real and imaginary parts on the real axis. We prescribe the real
part $P$, and we want to choose the imaginary part so that as large a
factor $e^{i\lambda z}$ as possible can be removed from the function while
the remaining function belongs to $\Hclass$. We begin by recalling the
definitions of the classes of functions that we will use.

\subsection{Choosing the imaginary part}

For an entire function $f$ we write $f^{*}(z) = \overline{f(\bar{z})}$,
and we say that $f$ is \textit{real} if $f^{*} = f$. Throughout the paper
we write $z = x + iy$ with $x,y \in \R$.

The \textit{Laguerre-P\'olya class}, denoted $\LP$, is the set of entire
functions that have a representation
\begin{equation} \label{eqn:LPproduct}
  P(z) = cz^{m}e^{az - \beta^{2}z^{2}/2}
    \prod_{k}\Bigl(1 - \frac{z}{x_{k}}\Bigr)e^{z/x_{k}},
\end{equation}
where $c \neq 0$ and $a$ are real numbers, $\beta \geq 0$, $m$ is a
nonnegative integer, and the $x_{k}$ are nonzero real numbers with
$\sum_{k}1/x_{k}^{2} < \infty$. The number $\beta$ is called the
\textit{Gaussian parameter} of $P$. The \textit{upper half-plane class},
denoted $\Hclass$, is the set of entire functions that have a
representation
\begin{equation} \label{eqn:Hweierstrass}
  \omega(z) = cz^{m}e^{az - \beta^{2}z^{2}/2}
    \prod_{k}\Bigl(1 - \frac{z}{\alpha_{k}}\Bigr)e^{z/\alpha_{k}},
\end{equation}
where $c \neq 0$ and $a$ are complex numbers, $\beta \geq 0$, $m$ is a
nonnegative integer, and the $\alpha_{k}$ are nonzero complex numbers. We
also require that $\im\alpha_{k} \geq 0$ for every $k$ and that
\[
  \sum_{k}\frac{1}{|\alpha_{k}|^{2}} < \infty
  \quad\text{and}\quad
  \sum_{k}\frac{\im\alpha_{k}}{|\alpha_{k}|^{2}} \leq \im a.
\]
In both representations the product can be finite, infinite, or empty. The
conditions on the numbers $x_{k}$ and $\alpha_{k}$ imply that it converges
absolutely and uniformly on compact sets. The class $\Hclass$ is Levin's
class $P^{*}$~\cite[Ch.~VIII, \S1, p.~334]{Levin1980}. In the notation of
Br\"and\'en and Chasse~\cite[pp.~179--180]{BrandenChasse2017},
$\Hclass = \overline{\mathcal{P}}(H^{*}) \setminus \{0\}$. The functions
$\omega$ in $\Hclass$ have no zeros in the open lower half-plane and
satisfy $|\omega(z)| \leq |\omega^{*}(z)|$ for
$y > 0$~\cite[Ch.~VII, p.~313]{Levin1980}.

Both classes can also be described by means of limits of polynomials. By
the theorem of Laguerre and P\'olya, the functions in $\LP$ are the
nonzero entire functions that are uniform limits on compact sets of real
polynomials having only real zeros. Similarly, the functions in $\Hclass$
are the nonzero entire functions that are uniform limits on compact sets
of polynomials whose zeros lie in the closed upper half-plane. (See
Levin~\cite[Ch.~VIII, Thms.~3 and~4, pp.~331--335]{Levin1980}.)

The last condition in the definition of $\Hclass$ says that the number
$\im a - \sum_{k}\im\alpha_{k}/|\alpha_{k}|^{2}$ is nonnegative. This
number is the defect of $\omega$, which we will define below. By
Proposition~\ref{prop:levin} it is the largest $\lambda \geq 0$ such that
$|\omega(z)| \leq e^{-2\lambda y}|\omega^{*}(z)|$ for $y > 0$. When
$\lambda = 0$, this is the inequality stated above.

Next we write the product \eqref{eqn:Hweierstrass} in a second form, which
we will use throughout the paper.

\begin{lemma} \label{lem:Hproduct}
  Every $\omega \in \Hclass$ can be written in the form
  \begin{equation} \label{eqn:Hproduct}
    \omega(z) = cz^{m}e^{\alpha z + id(\omega)z - \beta^{2}z^{2}/2}
      \prod_{k}\Bigl(1 - \frac{z}{\alpha_{k}}\Bigr)e^{z\re(1/\alpha_{k})},
  \end{equation}
  where $c \neq 0$ is complex, $m$ is a nonnegative integer,
  $\alpha \in \R$, $d(\omega) \geq 0$, $\beta \geq 0$, and the
  $\alpha_{k}$ are nonzero complex numbers with $\im\alpha_{k} \geq 0$,
  \[
    \sum_{k}\frac{1}{|\alpha_{k}|^{2}} < \infty,
    \quad\text{and}\quad
    \sum_{k}\frac{\im\alpha_{k}}{|\alpha_{k}|^{2}} < \infty.
  \]
  The product can be finite, infinite, or empty, and it converges
  absolutely and uniformly on compact sets. The representation is unique
  up to the order of the $\alpha_{k}$. Conversely, every function of this
  form belongs to $\Hclass$.
\end{lemma}

\begin{proof}
Let $\omega \in \Hclass$ have the representation~\eqref{eqn:Hweierstrass},
and let $s = \sum_{k}\im\alpha_{k}/|\alpha_{k}|^{2}$. The terms of this
series are nonnegative, and $s \leq \im a$ by the definition of $\Hclass$.
For each $k$ we have
\[
  e^{z/\alpha_{k}}
  = e^{z\re(1/\alpha_{k})}e^{-iz\im\alpha_{k}/|\alpha_{k}|^{2}}.
\]
Since $s$ is finite, the product of the second factors converges
absolutely and uniformly on compact sets to $e^{-isz}$. Hence we can move
these factors out of the product in~\eqref{eqn:Hweierstrass}, and the
product that remains converges in the same way. This
gives~\eqref{eqn:Hproduct} with $\alpha = \re a$ and
$d(\omega) = \im a - s \geq 0$.

Conversely, suppose that $\omega$ is given by~\eqref{eqn:Hproduct} with
the stated conditions, and define $s$ as above. Reversing the calculation
gives~\eqref{eqn:Hweierstrass} with $a = \alpha + i(d(\omega) + s)$. Since
$\im a = d(\omega) + s \geq s$, we have $\omega \in \Hclass$.

It remains to prove uniqueness. The function $\omega$ determines $m$, its
nonzero zeros $\alpha_{k}$ with their multiplicities, and the number
$c = \omega^{(m)}(0)/m!$. Hence it determines the exponential factor
in~\eqref{eqn:Hproduct}. The exponent vanishes at $0$, so it is also
determined, and its coefficients give $\alpha$, $d(\omega)$, and
$\beta \geq 0$.
\end{proof}

\begin{definition} \label{def:defect}
  The \textit{defect} of a function $\omega \in \Hclass$ is the number
  $d(\omega) \geq 0$ in the representation \eqref{eqn:Hproduct}, which is
  determined by $\omega$ according to Lemma~\ref{lem:Hproduct}.
  Equivalently (see \eqref{eqn:defectmax}),
  \[
    d(\omega) = \max\{\lambda \geq 0 \colon
      e^{-i\lambda z}\omega(z) \in \Hclass\}.
  \]
\end{definition}
In the notation of \eqref{eqn:Hweierstrass} we have
\[
  d(\omega) = \im a - \sum_{k}\frac{\im\alpha_{k}}{|\alpha_{k}|^{2}}.
\]

If $\omega \in \Hclass$, then we can write $\omega = P + iQ$, where
$P = (\omega + \omega^{*})/2$ and $Q = (\omega - \omega^{*})/(2i)$ are
real entire functions. By a theorem of
Levin~\cite[Ch.~VIII, Thm.~5, pp.~335--336]{Levin1980}, each of $P$ and
$Q$ is identically zero or belongs to $\LP$. In this paper we consider the
converse problem. Throughout the rest of the paper we let $P \in \LP$
unless we say otherwise. We seek real entire functions $Q$ for which
$P + iQ$ belongs to $\Hclass$. Note that $P$ is the real part of $P + iQ$
on the real axis.

\begin{definition} \label{def:admissible}
  A real entire function $Q$ is \textit{admissible} for $P$ if $P + iQ$
  belongs to $\Hclass$. We also call such a function $Q$ a
  \textit{partner} of $P$.
\end{definition}

Partners are easy to find. The choice $Q = 0$ always works, and so does
$Q = cP$ for any real number $c$. Suppose that the distinct zeros of $P$
are unbounded above and below, and write them in increasing order as
$a_{k}$ with $k \in \Z$. Choose real numbers $b_{k}$ such that
$a_{k} \leq b_{k} \leq a_{k + 1}$ for every $k$, choose $C > 0$, and let
\begin{equation} \label{eqn:interlacing}
  Q(z) = CP(z)\prod_{k \in \Z}
    \Bigl(\frac{1 + a_{k}^{2}}{1 + b_{k}^{2}}\Bigr)^{\!\! 1/2}
    \frac{b_{k} - z}{a_{k} - z}.
\end{equation}
The square roots are chosen so that every factor has absolute value $1$ at
$z = i$, and with this choice the product converges. If $y > 0$, then the
argument of the $k$th factor is the angle subtended at $z$ by the segment
$[a_{k},b_{k}]$. Since the interiors of these segments are disjoint, the
sum of the angles is at most $\pi$. Thus $\im(Q(z)/P(z)) \geq 0$ for
$y > 0$. By Proposition~\ref{prop:admissible} this inequality says that
$Q$ is a partner of $P$ (see \S\ref{subsec:interlacing}). When the
inequalities between the zeros are strict, this is the construction in
Levin~\cite[Ch.~VII, Thm.~1, pp.~308--309]{Levin1980}.

These examples show that $P$ can have many partners. The partners $Q = 0$
and $Q = cP$ give defect $0$, because every nonzero constant multiple of a
function in $\LP$ has defect $0$. We want to find partners that give a
larger defect.

\begin{problem}
  Given a function $P \in \LP$, find a function $Q$ that is admissible for
  $P$ and for which the defect $d(P + iQ)$ is as large as possible.
\end{problem}

We write
\[
  d_{\max}(P) = \sup\{d(P + iQ) \colon Q \text{ is admissible for } P\}.
\]
We will see in Theorem~\ref{thm:largest}(b) that the supremum is attained.
If $Q$ is admissible for $P$ and $d(P + iQ) = d_{\max}(P)$, we call $Q$ a
\textit{maximizing partner} of $P$. For example, let $P(z) = \cos(z)$.
With $Q(z) = \sin(z)$ we obtain $P(z) + iQ(z) = e^{iz}$, whose defect is
$1$. This is the maximum by Theorem~\ref{thm:largest}(a), because the
consecutive zeros of $P$ are a distance $\pi$ apart. Replacing $Q$ by
$A\sin(z)$ for $A > 0$ with $A \neq 1$ preserves admissibility and all the
zeros of $Q$, but gives defect $0$ (Example~\ref{ex:cosine}). Thus even
when the zeros of the partner are known, its normalization matters. In
general, if $Q$ is admissible for $P$, then so is $AQ$ for every $A > 0$,
and at most one value of $A$ gives a positive defect
(Corollary~\ref{cor:first}(c)). In particular, for given numbers $b_{k}$
at most one value of $C$ in \eqref{eqn:interlacing} gives a positive
defect. We want to know how large the defect can be and which partners
attain the largest value.

\subsection{The largest defect}

Let $L_{P}$ denote the supremum of the lengths of all open real intervals
containing no zero of $P$. We say that the distinct zeros of $P$ have
\textit{bounded gaps} if $L_{P} < \infty$. Equivalently, there is a number
$L > 0$ such that every closed interval of length $L$ contains a zero of
$P$. In particular, if the zeros are bounded above or bounded below, then
$L_{P} = \infty$.

The defect can also be described by means of a representation of $P$. Let
$Q$ be admissible for $P$, and let $\omega = P + iQ$. If
$e^{-i\lambda z}\omega(z)$ belongs to $\Hclass$ for some $\lambda \geq 0$,
then so does $h(z) = e^{-i\lambda z}\omega(z)/2$. Since
$P = (\omega + \omega^{*})/2$, we obtain
\begin{equation} \label{eqn:bcrep}
  P(z) = h(z)e^{i\lambda z} + h^{*}(z)e^{-i\lambda z}.
\end{equation}
Conversely, given such a representation with $h \in \Hclass$ and
$\lambda \geq 0$, let $\omega(z) = 2e^{i\lambda z}h(z)$. Then
$Q = (\omega - \omega^{*})/(2i)$ is admissible for $P$, and
$d(P + iQ) \geq \lambda$ (Lemma~\ref{lem:representation}).

The main result of this paper is the following theorem.

\begin{theorem} \label{thm:largest}
  Let $P \in \LP$. Then the following hold.
  \begin{enumerate}
    \item[\textup{(a)}] We have $d_{\max}(P) > 0$ if and only if the
      distinct zeros of $P$ have bounded gaps. If $L_{P} < \infty$, then
      \[
        \frac{\pi}{2L_{P}} \leq d_{\max}(P) \leq \frac{\pi}{L_{P}}.
      \]
    \item[\textup{(b)}] There is a function $Q$, admissible for $P$, such
      that $d(P + iQ) = d_{\max}(P)$.
    \item[\textup{(c)}] Let $\lambda > 0$. There is a function
      $h \in \Hclass$ such that
      $P(z) = h(z)e^{i\lambda z} + h^{*}(z)e^{-i\lambda z}$ if and only if
      $\lambda \leq d_{\max}(P)$.
  \end{enumerate}
\end{theorem}

The example $P(z) = \cos(z)$ above shows that the upper bound in (a) is
attained. In Example~\ref{ex:sharp} we give a family of periodic zero sets
for which $d_{\max}(P)L_{P}$ approaches $\pi/2$. Hence the constant
$\pi/2$ in the lower bound is also best possible. In part (c), when
$d_{\max}(P) > 0$, every maximizing partner $Q$ gives the representation
with $\lambda = d_{\max}(P)$ by means of the function
$h(z) = (P(z) + iQ(z))e^{-id_{\max}(P)z}/2$.

The following theorem shows that $d_{\max}(P)$ depends only on the
locations of the zeros of $P$.

\begin{theorem} \label{thm:multiplicities}
  Let $P \in \LP$. Suppose that $P = P_{1}R$, where $P_{1} \in \LP$, $R$
  is entire, and $P_{1}$ has the same distinct zeros as $P$. Then
  multiplication by $R$ is a bijection from the functions $Q_{1}$
  admissible for $P_{1}$ onto the functions $Q$ admissible for $P$. For
  each corresponding pair we have
  \[
    d(P + iQ) = d(P_{1} + iQ_{1}).
  \]
  In particular, $d_{\max}(P) = d_{\max}(P_{1})$, and the maximizing
  partners of $P$ are precisely the functions $RQ_{1}$ for which $Q_{1}$
  is a maximizing partner of $P_{1}$.
\end{theorem}

For example, let $P_{1}$ be the function obtained from the product
\eqref{eqn:LPproduct} by omitting the factor $e^{-\beta^{2}z^{2}/2}$ and
keeping one factor for each distinct zero. Then $P_{1}$ belongs to $\LP$,
has genus $0$ or $1$, and has only simple zeros. If two functions in $\LP$
have the same distinct zeros, then we can use the same function $P_{1}$
for both, and so they have the same value of $d_{\max}$. Thus neither the
multiplicities of the zeros nor the Gaussian factor affects $d_{\max}(P)$.
In the proofs we will not assume that the zeros of $P$ are simple, and we
make no assumption on the order or type of $P$.

We treat two special cases in detail. In the first case the distinct zeros
of $P$ form a periodic set, and $d_{\max}(P)$ is determined by finitely
many linear equations and inequalities (Theorem~\ref{thm:periodic}). In
the second case $P$ has exactly one distinct zero in each interval
$[kL, (k + 1)L)$ with $k \in \Z$, and we show that
$\pi/(4L) \leq d_{\max}(P) \leq \pi/L$ (Corollary~\ref{cor:onezero}).

\subsection{Differential operators and the zeros of polynomials}

Our interest in this problem comes from differential operators that narrow
the strip containing the zeros of a polynomial. For $r \geq 0$ let
\[
  S(r) = \{z \in \C \colon |\im z| \leq r\}.
\]
Let $D = d/dz$ denote differentiation. For an entire function
$\phi(z) = \sum_{n \geq 0}\tfrac{\phi^{(n)}(0)}{n!}z^{n}$ and a polynomial
$f$, we define the operator
\[
  \phi(D)f = \sum_{n \geq 0}\tfrac{\phi^{(n)}(0)}{n!}f^{(n)}.
\]
The sum is finite because $f^{(n)} = 0$ when $n$ exceeds the degree of
$f$. Thus $\phi(D)f$ is a polynomial.

For $\lambda > 0$ the operator $\cos(\lambda D)$ takes $f(z)$ to
$(f(z + i\lambda) + f(z - i\lambda))/2$. It leaves constants unchanged. If
$f$ is a nonconstant real polynomial with only real zeros, then so is
$\cos(\lambda D)f$. This is the polynomial case of P\'olya's
Hilfssatz~II~\cite[eq.~(36), p.~316]{Polya1926}. P\'olya notes on the same
page that this case also follows from a theorem of Biehler. De
Bruijn~\cite[Thm.~5, pp.~201--202]{deBruijn1950} obtained a quantitative
result for strips. If the zeros of a real polynomial $f$ lie in the strip
$S(r)$, then the zeros of $\cos(\lambda D)f$ lie in the strip
$S(\sqrt{\max\{r^{2} - \lambda^{2}, 0\}})$ (see
also~\cite[Thm.~1.6, p.~182]{BrandenChasse2017}).

Cardon~\cite[Def.~1.4, p.~408]{Cardon2015} defined \textit{complex zero
strip decreasing operators} on a class of real entire functions whose
Gaussian parameters are restricted according to the operator. For each
$r > 0$ there must be a number $\rho$ with $0 \leq \rho < r$ such that the
operator takes every function in the class whose zeros lie in $S(r)$ to a
function that vanishes identically or has all its zeros in $S(\rho)$. In
this paper we consider the action of these operators on real polynomials.
Br\"and\'en and Chasse~\cite[Thm.~1.8, p.~182]{BrandenChasse2017} extended
de Bruijn's theorem to the following family of operators.

\begin{proposition}[Br\"and\'en and Chasse] \label{prop:bc}
  Let $\lambda > 0$, let $h \in \Hclass$, and let
  \[
    \phi(z) = h(z)e^{i\lambda z} + h^{*}(z)e^{-i\lambda z}.
  \]
  Then for every $r \geq 0$ the operator $\phi(D)$ takes every real
  polynomial whose zeros lie in the strip $S(r)$ to a real polynomial that
  is identically zero or has all its zeros in the strip
  $S(\sqrt{\max\{r^{2} - \lambda^{2}, 0\}})$.
\end{proposition}

The statement of the theorem in~\cite{BrandenChasse2017} does not mention
the condition on $\lambda$, which is in the lemma of de Bruijn used in its
proof~\cite[Lem.~3.2, p.~191]{BrandenChasse2017}, or the possibility that
the image is identically zero. To include this possibility, let $f$ be a
nonconstant real polynomial whose zeros lie in $S(r)$, and let
$F(z) = h(D)f(z + i\lambda)$, so that $\phi(D)f = F + F^{*}$. The proof of
the theorem shows that $F$ satisfies condition~(iv)
of~\cite[Lem.~3.5, p.~192]{BrandenChasse2017} with
$\mu = \sqrt{\max\{r^{2} - \lambda^{2}, 0\}}$. Letting $w \to 0$ in that
condition and using Hurwitz's theorem~\cite[Thm.~2, p.~178]{Ahlfors1979},
we see that the real polynomial $F + F^{*}$ is identically zero or has no
zeros outside $S(\mu)$. If $f$ is constant, then so is $\phi(D)f$.

The operator $\cos(\lambda D)$ is the case $h(z) = 1/2$. Thus a
representation \eqref{eqn:bcrep} of $P$ gives an explicit bound for the
strip that contains the zeros of the polynomials $P(D)f$, and the bound
improves as $\lambda$ increases. This is our reason for seeking the
largest $\lambda$.

Br\"and\'en and
Chasse~\cite[\S6, item~(3), first question, p.~211]{BrandenChasse2017}
also ask, for a given function $P \in \LP$ of order $1$ and mean type, how
we can find a partner $Q \in \LP$ such that $(P + iQ)(D)$ has the form of
the operator $T$ in their Theorem~1.8. In the notation of
\eqref{eqn:bcrep} we want
\[
  P(z) + iQ(z) = 2h(z)e^{i\lambda z}
  \quad\text{with}\quad h \in \Hclass.
\]
The constant $2$ can be absorbed into $h$. If $\lambda = 0$ is allowed, we
can simply take $Q = P$. However, to narrow the strip by means of
Proposition~\ref{prop:bc} we need $\lambda > 0$.

Theorem~\ref{thm:largest} tells us when such a partner exists. There is a
partner with $\lambda > 0$ if and only if $L_{P} < \infty$, and in that
case we can take $\lambda = d_{\max}(P)$. Since $P$ has defect $0$ and
$P + iQ$ has positive defect, such a partner $Q$ is not identically zero.
Hence $Q$ belongs to $\LP$ by the theorem of Levin cited above. For
periodic zero sets Theorem~\ref{thm:periodic} gives a finite procedure for
constructing a maximizing partner.

For general zero sets with bounded gaps we obtain a partner of defect at
least $\pi/(2L_{P})$ in \S\ref{sec:largest} as the limit of a subsequence,
so in this case the construction is not explicit.

The growth assumptions in the question are neither necessary nor
sufficient. The construction works for every $P \in \LP$ with bounded
gaps. On the other hand, a function of order $1$ and mean type can have
arbitrarily long intervals without zeros. In Example~\ref{ex:longgaps} we
place zeros at $\pm k^{2}$ with multiplicity $k$. The multiplicities give
the required growth. However, the distance between consecutive squares
increases without bound, and this rules out every positive $\lambda$.

When $P$ has a Gaussian factor and its distinct zeros have bounded gaps,
we can improve the estimate obtained from Proposition~\ref{prop:bc}.
Removing the Gaussian factor leaves the largest defect unchanged, but the
factor gives a further reduction of the strip.

\begin{corollary} \label{cor:operator}
  Let $P \in \LP$ have Gaussian parameter $\beta$, and suppose that its
  distinct zeros have bounded gaps. Then for every $r \geq 0$ the operator
  $P(D)$ takes every real polynomial whose zeros lie in the strip $S(r)$
  to a real polynomial that is identically zero or has all its zeros in
  the strip
  \[
    S\bigl(\sqrt{\max\{r^{2} - \beta^{2} - d_{\max}(P)^{2}, 0\}}\bigr).
  \]
\end{corollary}

This is an upper bound for the half-width of the strip that contains the
zeros of the resulting polynomials. Some operators attain it, and a
particular operator can give a smaller strip, as we show in
\S\ref{sec:operator}. The proof combines Proposition~\ref{prop:bc} with a
theorem of Bleecker and Csordas on the operator $e^{-\beta^{2}D^{2}/2}$
(Proposition~\ref{prop:gaussianop}).

De Bruijn~\cite[Thms.~10 and~13, pp.~204--205]{deBruijn1950} obtained the
corresponding reduction for Fourier integrals. Suppose that the kernel
satisfies the hypotheses of de Bruijn's Theorem~10 and that the zeros of
the Fourier integral lie in $S(r)$. If we multiply the kernel by
$e^{\beta^{2}t^{2}/2}$, then by de Bruijn's Theorem~13 the zeros of the
resulting Fourier integral lie in
$S(\sqrt{\max\{r^{2} - \beta^{2}, 0\}})$. See also
Cardon~\cite[Thm.~1.5, p.~408]{Cardon2015}.

\subsection{Outline of the proof}

We will now describe the main steps in the proof of
Theorem~\ref{thm:largest}. First we consider the upper bound. On an
interval that contains no zero of $P$, the argument of $P + iQ$ stays in
an interval of length $\pi$, while its derivative is at least $d(P + iQ)$.
This gives the upper bound (\S\ref{sec:admissible}).

For the lower bound we must construct a partner. It is not easy to tell
from a choice of the numbers $b_{k}$ in \eqref{eqn:interlacing} whether
the resulting partner has positive defect, so we will work with the
quotient $M = Q/P$. If the defect is positive, then $M$ approaches $i$
exponentially as $y$ increases. For $\lambda > 0$, Lemma~\ref{lem:disk}
gives an inequality for $M$ that holds if and only if $Q$ is a partner
with defect at least $\lambda$. In \S\ref{sec:limits} we use this
inequality to take limits of partners and to prove that the supremum is
attained. Part (c) of the theorem then follows from
Lemma~\ref{lem:representation}.

To construct partners with positive defect, we first suppose that the
zeros contain an arithmetic progression $s + jT$ with $j \in \Z$ and
$T > 0$. The quotient $-\cot(\pi(z - s)/T)$ gives a partner of defect
$\pi/T$. If the zeros form several progressions with the same difference,
we can average the corresponding quotients. Each negative cotangent has an
expansion in powers of $e^{2\pi iz/T}$ with constant term $i$. We choose
the weights in the average so that the first $m$ succeeding terms vanish
for the largest possible $m$. In \S\ref{sec:periodic} we show that this
choice gives the largest defect among all partners when the set of zeros
is periodic.

To pass from periodic zeros to arbitrary zeros with bounded gaps, we
repeat finitely many consecutive zeros periodically, with a large period
$T$. If the first $n$ terms after the constant term vanish in the average
of the cotangents, then the average satisfies the inequality of
Lemma~\ref{lem:disk} with $\lambda = \pi(n + 1)/T$. For
$n = \lfloor T/(2L_{P})\rfloor$ this number is greater than
$\pi/(2L_{P})$. When we identify the ends of a period, we obtain a finite
problem on a circle, in which every angular gap is at most
$2\pi L_{P}/T \leq \pi/n$. Lemma~\ref{lem:circlenodes} says that under
this condition there are nonnegative weights that integrate every
trigonometric polynomial of degree at most $n$ exactly, and these weights
make the $n$ terms vanish. We have not found this sufficient condition in
the literature (see \S\ref{subsec:circle}).

It remains to let $T$ tend to infinity. The inequality for the averages
comes from Schwarz's lemma, and it holds with $\lambda = \pi/(2L_{P})$ for
every period (Lemma~\ref{lem:cotangents}). The poles introduced by the
repetition need not be zeros of $P$, but they leave every bounded set as
$T$ increases. So the compactness argument that shows that the supremum is
attained also gives a partner of defect at least $\pi/(2L_{P})$
(Lemma~\ref{lem:lowerbound}).

\subsection{Maximizing partners and exact quadrature}

Even when we know $d_{\max}(P)$, it may be difficult to choose among the
partners that attain it. For example, let $P(z) = \cos(z)\cos(z + \theta)$
with $0 < \theta < \pi/2$. The zeros of $P$ form two arithmetic
progressions, and either progression by itself gives a maximizing partner.
We can also use both progressions, in any proportion
(Example~\ref{ex:sharp}). So we ask whether there is a reason to prefer
one choice to all the others.

We consider this question in the second part of the paper. By
Proposition~\ref{prop:admissible}, the poles of $Q/P$ are simple and the
residue at $a_{k}$ is $-c_{k}/\pi$ with $c_{k} \geq 0$, where $c_{k} = 0$
if the quotient is analytic there. We call the numbers $c_{k}$ the weights
of the partner $Q$. For $\tau > 0$, let $\E_{\tau}$ denote the set of
entire functions $F$ for which $(1 + |z|^{2})|F(z)|e^{-a|y|}$ is bounded
for some $0 \leq a < \tau$. In \S\ref{sec:criterion} we show that the
weights of any partner giving defect at least $\lambda > 0$ satisfy
\[
  \sum_{k}c_{k}F(a_{k}) = \int_{\R}F(t)\,dt
  \quad\text{for every } F \in \E_{2\lambda}.
\]
Conversely, nonnegative weights that satisfy this formula determine
exactly one partner giving defect at least $\lambda$. Thus, when
$d_{\max}(P) > 0$, the number $2d_{\max}(P)$ is the largest $\tau$ for
which a quadrature formula with nonnegative weights at the zeros of $P$ is
exact on $\E_{\tau}$, and the weights that are exact for this $\tau$
describe all the maximizing partners (Corollary~\ref{cor:maximizers}).

In \S\ref{sec:quadraturesampling} we interpret this formula as a sampling
identity. The weight at a zero $a_{k}$ then measures how much we can lose
by omitting the sample there (\S\ref{sec:questions}). This gives a reason
to minimize the largest weight. For the product of two cosines in the
example above, we show in Example~\ref{ex:minmax} that this choice singles
out $Q = -P'/2$, even when we allow partners whose weights do not repeat
from one period to the next.

\subsection{Organization of the paper}

The rest of this paper has two parts. The first part concerns the largest
defect and differential operators. In \S\ref{sec:prelim} we express the
defect in terms of canonical products and in terms of the decay of
$\omega/\omega^{*}$ in the upper half-plane, and we recall several
theorems that will be needed in the proofs. In \S\ref{sec:admissible} we
describe the partners of $P$ by means of the partial fraction expansion of
$Q/P$, we characterize the partners of positive defect by an inequality,
and we prove Theorem~\ref{thm:multiplicities} and the upper bound in
Theorem~\ref{thm:largest}(a). In \S\ref{sec:limits} we prove parts (b) and
(c) of Theorem~\ref{thm:largest} by taking limits of partners. In
\S\ref{sec:periodic} we determine $d_{\max}(P)$ when the distinct zeros
form a periodic set. In \S\ref{sec:largest} we prove the lower bound in
Theorem~\ref{thm:largest}(a). In \S\ref{sec:onezero} we give further
examples, and we consider functions with one distinct zero in each
interval of a partition. In \S\ref{sec:operator} we prove
Corollary~\ref{cor:operator}.

The second part concerns quadrature and sampling. In \S\ref{sec:criterion}
we characterize the defect by a quadrature formula and describe all the
maximizing partners. In \S\ref{sec:quadraturesampling} we relate this
formula to sampling and to the theory of de Branges. Finally, in
\S\ref{sec:questions} we suggest questions for further study, and we
discuss how to choose among the maximizing partners.

The theorems, propositions, lemmas, corollaries, and examples of this
paper have been formalized and verified in Lean~4. The Lean files are
included with the arXiv version of this paper as ancillary files.

\part{Positive defect and differential operators}

\section{Canonical products and the defect} \label{sec:prelim}

In this section we express the defect in terms of the canonical product
and in terms of the decay of $\omega/\omega^{*}$ in the upper half-plane.
We also collect the facts about $\LP$ and about real meromorphic functions
that we will need in the proofs of the main results.

\subsection{The defect and the canonical product}
\label{subsec:levinclass}

Let $\omega \in \Hclass$ have the representation \eqref{eqn:Hproduct},
which is unique by Lemma~\ref{lem:Hproduct}. We call $\beta$ the
\textit{Gaussian parameter} of $\omega$. For real $\lambda$ we have
\begin{equation} \label{eqn:defectmax}
  e^{-i\lambda z}\omega(z) \in \Hclass
  \quad\Longleftrightarrow\quad \lambda \leq d(\omega).
\end{equation}
To see this, note that multiplication by $e^{-i\lambda z}$ replaces
$d(\omega)$ by $d(\omega) - \lambda$ in \eqref{eqn:Hproduct} and changes
nothing else. If $\lambda \leq d(\omega)$, then the new function belongs
to $\Hclass$ and has defect $d(\omega) - \lambda$. Conversely, if
$e^{-i\lambda z}\omega(z)$ belongs to $\Hclass$ and has defect $d'$, then
multiplying its representation by $e^{i\lambda z}$ and comparing exponents
gives $d(\omega) = d' + \lambda \geq \lambda$. In particular,
$\omega(z) = e^{id(\omega)z}\omega_{0}(z)$, where the function
$\omega_{0} \in \Hclass$ has defect $0$. For example, $e^{i\lambda z}$ and
$e^{-\beta^{2}z^{2}/2}e^{i\lambda z}$ have defect $\lambda$ when
$\lambda,\beta \geq 0$.

If $\omega_{1}$ and $\omega_{2}$ belong to $\Hclass$, then so does their
product, and the defect of the product is $d(\omega_{1}) + d(\omega_{2})$.
We see this by multiplying their representations \eqref{eqn:Hproduct}. We
use this property in the next lemma, which relates the representation
\eqref{eqn:bcrep} of $P$ to the defect.

\begin{lemma} \label{lem:representation}
  Let $\lambda \geq 0$. The following conditions are equivalent.
  \begin{enumerate}
    \item[\textup{(a)}] There is a function $h \in \Hclass$ such that
      $P(z) = h(z)e^{i\lambda z} + h^{*}(z)e^{-i\lambda z}$.
    \item[\textup{(b)}] There is a function $Q$, admissible for $P$, such
      that the defect of $\omega = P + iQ$ is at least $\lambda$.
  \end{enumerate}
  If $Q$ and $\omega$ are as in \textup{(b)}, then the function
  $h(z) = \omega(z)e^{-i\lambda z}/2$ is as in \textup{(a)}, and its
  defect is $d(\omega) - \lambda$.
\end{lemma}

\begin{proof}
  Suppose that (b) holds, and let $h(z) = \omega(z)e^{-i\lambda z}/2$. By
  \eqref{eqn:defectmax} the function $h$ belongs to $\Hclass$ and has
  defect $d(\omega) - \lambda$. Since
  $h^{*}(z) = \omega^{*}(z)e^{i\lambda z}/2$, we have
  \[
    h(z)e^{i\lambda z} + h^{*}(z)e^{-i\lambda z}
    = \frac{\omega(z) + \omega^{*}(z)}{2} = P(z).
  \]
  This proves (a) and the last statement of the lemma.

  Conversely, suppose that (a) holds, and let
  $\omega(z) = 2h(z)e^{i\lambda z}$. The function $e^{i\lambda z}$ belongs
  to $\Hclass$ and has defect $\lambda$. Thus $\omega \in \Hclass$, and
  $d(\omega) = d(h) + \lambda \geq \lambda$. Since
  $(\omega + \omega^{*})/2 = P$, the real entire function
  $Q = (\omega - \omega^{*})/(2i)$ satisfies $\omega = P + iQ$. Thus (b)
  holds. This proves the lemma.
\end{proof}

The name defect comes from the theory of entire functions of exponential
type. For a function $\omega$ of exponential type,
Levin~\cite[Ch.~VII, p.~319]{Levin1980} defines the defect by means of the
indicator of $\omega$. If such a function belongs to $\Hclass$, then
Levin's defect is the number $d(\omega)$ of Definition~\ref{def:defect}.
This follows from Corollaries~3 and~5 of
Levin~\cite[\S27.1, pp.~218--219]{Levin1996}. The first corollary says
that $\omega$ belongs to Levin's class $P$, and the second gives its
defect as $d(\omega)$ in the notation of \eqref{eqn:Hproduct}. We will not
use the indicator in this paper, and the functions in $\Hclass$ that we
consider need not have exponential type.

\subsection{The defect and the decay in the upper half-plane}

The following proposition expresses the defect by the decay of
$\omega/\omega^{*}$ in the upper half-plane. The function $\omega$ may
have a positive Gaussian parameter, and it need not have finite
exponential type. In this proposition and in \eqref{eqn:defectM} we use
the convention $\log(0) = -\infty$.

\begin{proposition} \label{prop:levin}
  Let $\omega \in \Hclass$. Then $\omega$ has no zeros in the open lower
  half-plane, and the quotient $\omega/\omega^{*}$ is analytic for
  $y > 0$. For $\lambda \geq 0$ we have $\lambda \leq d(\omega)$ if and
  only if
  \begin{equation} \label{eqn:levinbound}
    |\omega(z)| \leq e^{-2\lambda y}|\omega^{*}(z)|
    \quad\text{for every } z \text{ with } y > 0.
  \end{equation}
  Furthermore,
  \begin{equation} \label{eqn:defectlimit}
    d(\omega) = -\frac{1}{2}\limsup_{y \to \infty}\frac{1}{y}
      \log\left|\frac{\omega(iy)}{\omega^{*}(iy)}\right|.
  \end{equation}
\end{proposition}

\begin{proof}
  By \eqref{eqn:Hproduct} the zeros of $\omega$ are the $\alpha_{k}$ and
  possibly $0$, so $\omega$ has no zeros in the open lower half-plane.
  Thus $\omega^{*}$ has no zeros in the open upper half-plane, and
  $\omega/\omega^{*}$ is analytic for $y > 0$. The factors $c$, $z^{m}$,
  $e^{\alpha z - \beta^{2}z^{2}/2}$, and $e^{z\re(1/\alpha_{k})}$ of
  $\omega$ have the same absolute values as the corresponding factors of
  $\omega^{*}$. Hence, for $y > 0$,
  \begin{equation} \label{eqn:quotientproduct}
    \left|\frac{\omega(z)}{\omega^{*}(z)}\right|
    = e^{-2d(\omega)y}\prod_{k}
      \left|\frac{z - \alpha_{k}}{z - \bar{\alpha}_{k}}\right|
    \leq e^{-2d(\omega)y},
  \end{equation}
  because $\im\alpha_{k} \geq 0$ for every $k$. This gives
  \eqref{eqn:levinbound} when $0 \leq \lambda \leq d(\omega)$.

  Next we prove \eqref{eqn:defectlimit}. Let $B(z)$ be the product over
  $k$ in \eqref{eqn:quotientproduct}, and let
  \[
    \ell = \limsup_{y \to \infty}\frac{1}{y}\log B(iy).
  \]
  By \eqref{eqn:quotientproduct} the right side of \eqref{eqn:defectlimit}
  is $d(\omega) - \ell/2$, and $\ell \leq 0$. We must show that
  $\ell \geq 0$. The idea is that removing finitely many zeros does not
  change the rate of decay on the imaginary axis, while the product over
  the remaining zeros is as close to $1$ at $z = i$ as we like if enough
  zeros are removed. Let $\sigma$ be any real number with $\sigma > \ell$.
  Then $B(iy) \leq e^{\sigma y}$ for all sufficiently large $y$. We will
  show that $\sigma \geq 0$.

  Each real $\alpha_{k}$ contributes a factor equal to $1$ to $B$, so we
  may omit the real $\alpha_{k}$ and number the others $\alpha_{1}$,
  $\alpha_{2}$, \ldots. For $N \geq 0$ let
  \[
    \omega_{N}(z) = \prod_{k > N}\Bigl(1 - \frac{z}{\alpha_{k}}\Bigr)
      e^{z\re(1/\alpha_{k})}
    \quad\text{and}\quad
    F_{N}(z) = e^{i\sigma z}\frac{\omega_{N}(z)}{\omega_{N}^{*}(z)},
  \]
  where an empty product is $1$. The zeros of $\omega_{N}^{*}$ lie in the
  open lower half-plane, so $F_{N}$ is analytic on a neighborhood of the
  closed upper half-plane. For $y \geq 0$ we have
  \[
    |F_{N}(z)| = e^{-\sigma y}\prod_{k > N}
      \left|\frac{z - \alpha_{k}}{z - \bar{\alpha}_{k}}\right|
    \leq e^{|\sigma||z|},
  \]
  and $|F_{N}(x)| = 1$ for real $x$. For each $k \leq N$ the quotient
  $|iy - \alpha_{k}|/|iy - \bar{\alpha}_{k}|$ tends to $1$ as
  $y \to \infty$. Hence $|F_{N}(iy)| \leq 2e^{-\sigma y}B(iy) \leq 2$ for
  all sufficiently large $y$, and so $F_{N}$ is bounded on the positive
  imaginary axis. The bound $|F_{N}(z)| \leq e^{|\sigma||z|}$ shows that
  $F_{N}$ has order at most $1$, which is less than $2$. By the
  Phragm\'en-Lindel\"of theorem for
  angles~\cite[Ch.~I, Thm.~21, p.~49]{Levin1980}, applied in the first and
  second quadrants, $F_{N}$ is bounded in the upper half-plane. Since
  $|F_{N}| = 1$ on the real axis, the theorem for bounded
  functions~\cite[Ch.~I, Thm.~20, p.~48]{Levin1980} gives
  $|F_{N}(z)| \leq 1$ for $y > 0$. At $z = i$ this says that
  \[
    \left|\frac{\omega_{N}(i)}{\omega_{N}^{*}(i)}\right|
    \leq e^{\sigma}
    \quad\text{for every } N \geq 0.
  \]
  Moreover, $\omega_{N}(i) \to 1$ and $\omega_{N}^{*}(i) \to 1$ as
  $N \to \infty$, since the product in \eqref{eqn:Hproduct} converges
  absolutely by the convergence of the two series in
  Lemma~\ref{lem:Hproduct}. Hence $1 \leq e^{\sigma}$, and so
  $\sigma \geq 0$. Since $\sigma$ was an arbitrary real number greater
  than $\ell$, it follows that $\ell \geq 0$. Thus $\ell = 0$, which
  proves \eqref{eqn:defectlimit}.

  Finally, suppose that \eqref{eqn:levinbound} holds for some
  $\lambda \geq 0$. Taking $z = iy$, we see that the upper limit in
  \eqref{eqn:defectlimit} is at most $-2\lambda$. Hence
  $\lambda \leq d(\omega)$.
\end{proof}

Now let $\omega = P + iQ$, where $P \in \LP$ and $Q$ is a real entire
function. Then $\omega^{*} = P - iQ$, and expanding the squares gives
\begin{equation} \label{eqn:difference}
  |\omega^{*}(z)|^{2} - |\omega(z)|^{2}
  = 4\im\bigl(Q(z)\overline{P(z)}\bigr)
  = 4|P(z)|^{2}\im\frac{Q(z)}{P(z)},
\end{equation}
where the last expression is used when $P(z) \neq 0$. Thus the inequality
$|\omega(z)| \leq |\omega^{*}(z)|$ for $y > 0$ says that $Q/P$ maps the
open upper half-plane into the closed upper half-plane. Levin makes this
observation for functions of exponential type in the remark following
Corollary~3~\cite[\S27.1, pp.~218--219]{Levin1996}. The calculation above
requires no restriction on the growth of $\omega$.

\subsection{\texorpdfstring{The function $P$}{The function P}}
\label{subsec:functionP}

A function $P \in \LP$ is real and has only real zeros. In its
representation \eqref{eqn:LPproduct}, $m$ is the multiplicity at the
origin, and the $x_{k}$ are the nonzero real zeros repeated according to
multiplicity. Throughout the paper we write $a_{k}$ for the distinct zeros
of $P$, including the origin when it is a zero, and we write $m_{k}$ for
the multiplicity of $a_{k}$. The representation \eqref{eqn:LPproduct} is a
representation \eqref{eqn:Hproduct} with $\alpha = a$ and with the numbers
$x_{k}$ as the $\alpha_{k}$. Hence $P$ belongs to $\Hclass$ and
$d(P) = 0$.

Conversely, every real function in $\Hclass$ belongs to $\LP$. To prove
this, let $\omega \in \Hclass$ be real. Its zeros lie in the closed upper
half-plane and are symmetric about the real axis, so they are real. Thus
the zero factors in \eqref{eqn:Hproduct} are real entire functions.
Conjugating that product and using the fact that $\omega$ is real, we
obtain $\bar{c}e^{-id(\omega)z} = ce^{id(\omega)z}$ for all $z$. So
$c = \bar{c}$ and $d(\omega) = 0$. Hence \eqref{eqn:Hproduct} is a
representation \eqref{eqn:LPproduct} of $\omega$.

The product \eqref{eqn:LPproduct} gives
$\sum_{a_{k} \neq 0}m_{k}/a_{k}^{2} < \infty$. Since each $m_{k} \geq 1$,
it follows that
\begin{equation} \label{eqn:zerosum}
  \sum_{k}\frac{1}{1 + a_{k}^{2}} < \infty,
\end{equation}
where the sum is over the distinct zeros. In particular, any bounded
family of nonnegative numbers $c_{k}$ satisfies
$\sum_{k}c_{k}/(1 + a_{k}^{2}) < \infty$.

Write $P(z) = e^{-\beta^{2}z^{2}/2}P_{0}(z)$. By \eqref{eqn:LPproduct} the
function $P_{0}$ belongs to $\LP$. Its Gaussian parameter is $0$, it has
genus at most $1$, and it has the same zeros as $P$, with the same
multiplicities.

\subsection{Real meromorphic functions with nonnegative imaginary part}
\label{subsec:herglotz}

A meromorphic function on $\C$ is \textit{real} if it takes real values at
the real points that are not poles. We will need the following form of a
theorem of \v{C}ebotarev (see
Levin~\cite[Ch.~VII, Thm.~2, pp.~310--311]{Levin1980}).

\begin{proposition}[\v{C}ebotarev] \label{prop:chebotarev}
  Let $W$ be a real meromorphic function on $\C$ that is analytic and
  satisfies $\im W(z) \geq 0$ for $y > 0$. Then the poles $a_{k}$ of $W$
  are real and simple, and
  \[
    W(z) = pz + q + \sum_{k}A_{k}
      \Bigl(\frac{1}{a_{k} - z} - \frac{a_{k}}{1 + a_{k}^{2}}\Bigr),
  \]
  where $p \geq 0$, $q = \re W(i)$, $A_{k} > 0$, and
  $\sum_{k}A_{k}/(1 + a_{k}^{2}) < \infty$.
\end{proposition}

Here $-A_{k}$ is the residue of $W$ at the pole $a_{k}$. Levin's theorem
concerns functions that satisfy $\im W(z)\im z > 0$ for $y \neq 0$. In
Levin's formula~(7.05) the origin is not a pole, and the subtracted term
is $1/a_{k}$. We will apply the proposition to quotients that may have a
pole at the origin or may be constant, so we deduce the stated form from
Levin's theorem by a translation.

\begin{proof}
  If $W$ is constant, then the constant is real, and the representation
  holds with $p = 0$ and with no poles. Now suppose that $W$ is not
  constant. Then the open mapping theorem shows that $\im W(z) > 0$ for
  $y > 0$. Since $W$ is real, we have $W(\bar{z}) = \overline{W(z)}$, and
  hence $\im W(z)\im z > 0$ for $y \neq 0$. Let $t_{0}$ be a real number
  that is not a pole of $W$. Levin's theorem, applied to the function
  $z \mapsto W(z + t_{0})$, shows that every pole of $W$ is real and
  simple and gives
  \[
    W(z) = p(z - t_{0}) + q_{0} + \sum_{k}A_{k}
      \Bigl(\frac{1}{a_{k} - z} - \frac{1}{a_{k} - t_{0}}\Bigr),
  \]
  where $p \geq 0$, $q_{0}$ is real, $A_{k} > 0$ (Levin states that
  $A_{k} \geq 0$, and $A_{k} \neq 0$ because $a_{k}$ is a pole), and
  $\sum_{k}A_{k}/(a_{k} - t_{0})^{2} < \infty$. Each of the numbers
  \[
    \frac{1}{1 + a_{k}^{2}} \quad\text{and}\quad
    \left|\frac{1}{a_{k} - t_{0}} - \frac{a_{k}}{1 + a_{k}^{2}}\right|
    = \left|\frac{1 + a_{k}t_{0}}{(a_{k} - t_{0})(1 + a_{k}^{2})}\right|
  \]
  is at most $(1 + t_{0}^{2})/(a_{k} - t_{0})^{2}$, because
  $(a_{k} - t_{0})^{2}$ and $(1 + a_{k}t_{0})^{2}$ are at most
  $(1 + a_{k}^{2})(1 + t_{0}^{2})$ by the Cauchy-Schwarz inequality. Thus
  $\sum_{k}A_{k}/(1 + a_{k}^{2}) < \infty$, and replacing
  $1/(a_{k} - t_{0})$ by $a_{k}/(1 + a_{k}^{2})$ in the series changes its
  sum by a real constant. This gives the representation of the proposition
  with a real number $q$. Since $1/(a_{k} - i)$ has real part
  $a_{k}/(1 + a_{k}^{2})$, the real parts of $pz$ and of each summand
  vanish at $z = i$, so $q = \re W(i)$. This proves the proposition.
\end{proof}

Levin~\cite[\S27.2, Prob.~1, p.~221]{Levin1996} attributes the
representation to \v{C}ebotarev and Montel. As Levin
notes~\cite[\S27.2, p.~222]{Levin1996}, it is a particular case of
R.~Nevanlinna's representation for analytic functions mapping the upper
half-plane into itself. In the notation of
Levin~\cite[\S14.1, eqs.~(3)--(4), p.~100]{Levin1996}, the measure $\nu$
has mass $\pi A_{k}$ at $a_{k}$ and no other mass.

\section{Admissible partners and the upper gap bound}
\label{sec:admissible}

Throughout this section $P$ is a function in $\LP$ with distinct zeros
$a_{k}$. We describe the partners of $P$ by means of the partial fraction
expansion of $Q/P$. Then we prove Theorem~\ref{thm:multiplicities},
characterize the partners of positive defect by an inequality for $Q/P$,
and prove the upper bound in Theorem~\ref{thm:largest}(a).

\subsection{The partial fraction expansion of \texorpdfstring{$Q/P$}{Q/P}}

For real entire $Q$, formula \eqref{eqn:difference} connects the
half-plane inequality for $P + iQ$ with the sign of $\im(Q/P)$. The poles
of $Q/P$ can occur only at the distinct zeros $a_{k}$ of $P$. By
Proposition~\ref{prop:chebotarev}, a real meromorphic function with poles
only at these points and with nonnegative imaginary part for $y > 0$ has
the form
\begin{equation} \label{eqn:M}
  M(z) = pz + q + \frac{1}{\pi}\sum_{k}c_{k}
    \Bigl(\frac{1}{a_{k} - z} - \frac{a_{k}}{1 + a_{k}^{2}}\Bigr),
\end{equation}
where $p \geq 0$, $q = \re M(i)$, and the \textit{weights} $c_{k}$ are
nonnegative numbers satisfying $\sum_{k}c_{k}/(1 + a_{k}^{2}) < \infty$.
We let $c_{k} = 0$ if $M$ is analytic at $a_{k}$. Since
\begin{equation} \label{eqn:summand}
  \frac{1}{a_{k} - z} - \frac{a_{k}}{1 + a_{k}^{2}}
  = \frac{1 + a_{k}z}{(a_{k} - z)(1 + a_{k}^{2})},
\end{equation}
the series in \eqref{eqn:M} converges absolutely and uniformly on compact
sets containing no zero of $P$. Thus $M$ is a real meromorphic function
whose poles are simple and are the points $a_{k}$ with $c_{k} > 0$. Since
$P$ cancels these poles, $PM$ is a real entire function. For $y \neq 0$,
taking imaginary parts in \eqref{eqn:M} gives
\begin{equation} \label{eqn:imM}
  \im M(z) = y\biggl[p + \frac{1}{\pi}\sum_{k}
    \frac{c_{k}}{(x - a_{k})^{2} + y^{2}}\biggr].
\end{equation}
Because of the factor $1/\pi$, for $y > 0$ the $k$th term of the series
contributes $c_{k}$ times the Poisson kernel of integral $1$.

The following proposition says that the partners of $P$ are precisely the
functions $PM$. It follows from the results of Levin and \v{C}ebotarev.

\begin{proposition} \label{prop:admissible}
  Let $Q$ be a real entire function. The following conditions are
  equivalent.
  \begin{enumerate}
    \item[\textup{(a)}] The function $Q$ is admissible for $P$.
    \item[\textup{(b)}] We have $\im(Q(z)/P(z)) \geq 0$ for every $z$ with
      $y > 0$.
    \item[\textup{(c)}] There are a number $p \geq 0$, a real number $q$,
      and weights $c_{k}$ such that $Q(z) = P(z)M(z)$, where $M$ is given
      by \eqref{eqn:M}.
  \end{enumerate}
\end{proposition}

Krein and Levin independently proved a related characterization, the
generalized Hermite-Biehler theorem (see
Levin~\cite[\S27.3, Thm.~2, pp.~222--223, note~29]{Levin1996}). That
theorem concerns functions of exponential type that are not constant
multiples of real entire functions. Its conditions involve interlacing
zeros and coinciding indicator diagrams. In
Proposition~\ref{prop:admissible} the function $P$ may be any function in
$\LP$, and condition (b) imposes no prior growth restriction on $Q$. The
case $Q = cP$ with $c$ real is included.

\begin{proof}[Proof of Proposition~\ref{prop:admissible}]
  We prove that (a) implies (b), that (b) implies (c), and that (c)
  implies (a). Let $\omega = P + iQ$.

  Suppose that (a) holds. Proposition~\ref{prop:levin} gives
  $|\omega(z)| \leq |\omega^{*}(z)|$ for $y > 0$. The zeros of $P$ are
  real, so $Q/P$ is analytic in the open upper half-plane, and
  \eqref{eqn:difference} gives (b).

  Suppose that (b) holds. The real meromorphic function $M = Q/P$
  satisfies the hypotheses of Proposition~\ref{prop:chebotarev}. Its poles
  can occur only at zeros of $P$. Let $c_{k}$ be $-\pi$ times its residue
  at $a_{k}$, with $c_{k} = 0$ when $M$ is analytic there. Then the
  proposition gives (c) with $q = \re M(i)$.

  Suppose that (c) holds. To prove that $\omega \in \Hclass$, we truncate
  the product \eqref{eqn:LPproduct} and the series \eqref{eqn:M} at the
  same zeros. Let $P_{N}$ be obtained from \eqref{eqn:LPproduct} by
  retaining the factor $cz^{m}e^{az - \beta^{2}z^{2}/2}$ and the factors
  with $|x_{k}| \leq N$, and let $M_{N}$ be obtained from \eqref{eqn:M} by
  retaining $pz + q$ and the terms with $|a_{k}| \leq N$.

  Since $P_{N}$ cancels the poles of $M_{N}$, the function
  $P_{N}(1 + iM_{N})$ is a polynomial times an exponential
  $e^{r_{N}z - \beta^{2}z^{2}/2}$ with $r_{N}$ real. For $y < 0$ we have
  $\im M_{N}(z) \leq 0$ by \eqref{eqn:imM}, so $1 + iM_{N}(z) \neq 0$.
  Hence the polynomial has no zeros in the open lower half-plane. By
  factoring it, we see that $P_{N}(1 + iM_{N})$ has a representation
  \eqref{eqn:Hproduct} with a finite product and a real number $\alpha$.
  So it belongs to $\Hclass$. On each circle centered at the origin that
  contains no zero of $P$, these functions converge uniformly to
  $P(1 + iM) = \omega$ as $N \to \infty$. By the maximum modulus
  principle~\cite[\S12.1, p.~253]{Rudin1987} they converge uniformly
  throughout the disk bounded by the circle. We can take circles of
  arbitrarily large radius, and $\omega$ is not identically zero because
  $P$ is not. Each function in $\Hclass$ is a uniform limit on compact
  sets of polynomials whose zeros lie in the closed upper half-plane
  (\S\ref{sec:intro}), so a nonzero uniform limit on compact sets of
  functions in $\Hclass$ is also such a limit. Hence $\omega \in \Hclass$.
  This proves (a) and completes the proof of the proposition.
\end{proof}

Next we show how to find the weights and the defect of a partner $Q$ from
the quotient $M = Q/P$. For the defect we will use the formulas
\begin{equation} \label{eqn:omegaM}
  \omega = iP(M - i) \quad\text{and}\quad \omega^{*} = -iP(M + i)
\end{equation}
for $\omega = P + iQ$. They show that the quotient $\omega/\omega^{*}$
depends only on $M$.

\begin{corollary} \label{cor:weights}
  Let $Q$ be admissible for $P$, let $\omega = P + iQ$, and let $M = Q/P$
  be given by \eqref{eqn:M}.
  \begin{enumerate}
    \item[\textup{(a)}] The function $Q$ determines $p$, $q$, and the
      weights $c_{k}$. At a zero $a_{k}$ of multiplicity $m_{k}$, the
      function $Q$ vanishes to order at least $m_{k} - 1$, and
      \[
        c_{k} = -\pi\operatorname*{Res}_{z = a_{k}}\frac{Q(z)}{P(z)}
        = -\pi m_{k}\frac{Q^{(m_{k} - 1)}(a_{k})}{P^{(m_{k})}(a_{k})}.
      \]
      The weight is positive if and only if $Q$ vanishes to order exactly
      $m_{k} - 1$ at $a_{k}$, that is, if and only if
      $Q^{(m_{k} - 1)}(a_{k}) \neq 0$.
    \item[\textup{(b)}] The defect of $\omega$ is
      \begin{equation} \label{eqn:defectM}
        d(\omega) = -\frac{1}{2}\limsup_{y \to \infty}
          \frac{\log|M(iy) - i|}{y}.
      \end{equation}
  \end{enumerate}
\end{corollary}

\begin{proof}
  We first prove (a). By \eqref{eqn:M}, near each $a_{k}$ we may write
  \[
    P(z) = (z - a_{k})^{m_{k}}g_{k}(z) \quad\text{and}\quad
    M(z) = -\frac{c_{k}}{\pi(z - a_{k})} + h_{k}(z),
  \]
  where $g_{k}$ and $h_{k}$ are analytic there and
  $g_{k}(a_{k}) = P^{(m_{k})}(a_{k})/m_{k}! \neq 0$. Thus in the Taylor
  expansion of $Q = PM$ at $a_{k}$ all terms of degree less than
  $m_{k} - 1$ vanish, and the coefficient of $(z - a_{k})^{m_{k} - 1}$ is
  $-c_{k}g_{k}(a_{k})/\pi$. This gives the stated derivative formula and
  determines the weights, including the zero weights. Since
  $1/(a_{k} - i) = (a_{k} + i)/(1 + a_{k}^{2})$, evaluating \eqref{eqn:M}
  at $i$ gives
  \[
    q = \re M(i) \quad\text{and}\quad
    p = \im M(i) - \frac{1}{\pi}\sum_{k}\frac{c_{k}}{1 + a_{k}^{2}}.
  \]
  Thus $Q$ also determines $p$ and $q$. This proves (a).

  Next we prove (b). By \eqref{eqn:omegaM}, for $y > 0$ we have
  \[
    \left|\frac{\omega(iy)}{\omega^{*}(iy)}\right|
    = \frac{|M(iy) - i|}{|M(iy) + i|}.
  \]
  Since $\im M(iy) \geq 0$, we have $|M(iy) + i| \geq 1$. For an upper
  bound, recall from \eqref{eqn:summand} that the $k$th term of the sum
  following the factor $1/\pi$ in \eqref{eqn:M} is
  $c_{k}(1 + a_{k}z)/((a_{k} - z)(1 + a_{k}^{2}))$. If $y \geq 1$, then
  $1 + a_{k}^{2}y^{2} \leq y^{2}(a_{k}^{2} + y^{2})$, so at $z = iy$ the
  absolute value of this term is at most $c_{k}y/(1 + a_{k}^{2})$. Hence
  there is a constant $C$ with $|M(iy) + i| \leq Cy$ for $y \geq 1$.
  Therefore, $y^{-1}\log|M(iy) + i| \to 0$ as $y \to \infty$. Now
  \eqref{eqn:defectlimit} gives \eqref{eqn:defectM}. This proves the
  corollary.
\end{proof}

We can now prove Theorem~\ref{thm:multiplicities}.

\begin{proof}[Proof of Theorem~\ref{thm:multiplicities}]
  The functions $P$ and $P_{1}$ have the same distinct zeros, so the
  functions $M$ of the form \eqref{eqn:M} are the same for both. By
  Proposition~\ref{prop:admissible}, the functions admissible for $P_{1}$
  are the functions $P_{1}M$, and the functions admissible for $P$ are the
  functions $PM$, where $M$ runs over the functions of the form
  \eqref{eqn:M}. For each such $M$ we have
  \[
    Q_{1} = P_{1}M \quad\text{and}\quad Q = PM = RQ_{1}.
  \]
  Thus multiplication by $R$ takes the functions admissible for $P_{1}$
  onto the functions admissible for $P$, and it is one-to-one because $R$
  is not identically zero. For each corresponding pair,
  \eqref{eqn:defectM} computes both defects from the same function $M$.
  Hence $d(P + iQ) = d(P_{1} + iQ_{1})$. Taking the supremum over all
  pairs gives $d_{\max}(P) = d_{\max}(P_{1})$, and $Q$ attains the largest
  defect for $P$ if and only if $Q_{1}$ attains the largest defect for
  $P_{1}$. This completes the proof of Theorem~\ref{thm:multiplicities}.
\end{proof}

\subsection{Partners with interlacing zeros} \label{subsec:interlacing}

We will now justify the construction \eqref{eqn:interlacing} of partners
in \S\ref{sec:intro}. Suppose that the distinct zeros $a_{k}$ of $P$ are
indexed in increasing order by $k \in \Z$, let
$a_{k} \leq b_{k} \leq a_{k + 1}$ for every $k$, and let $C > 0$. For
every $z$ outside the interval $[a_{k},b_{k}]$ the $k$th factor in
\eqref{eqn:interlacing} is
\[
  \Bigl(\frac{1 + a_{k}^{2}}{1 + b_{k}^{2}}\Bigr)^{1/2}
    \frac{b_{k} - z}{a_{k} - z}
  = \exp\biggl(\int_{a_{k}}^{b_{k}}
    \Bigl(\frac{1}{t - z} - \frac{t}{1 + t^{2}}\Bigr)\,dt\biggr),
\]
and the integrand is $(1 + tz)/((t - z)(1 + t^{2}))$. When $z$ belongs to
a compact set and $|t|$ is large, the absolute value of the integrand is
at most a constant multiple of $1/(1 + t^{2})$. Only finitely many of the
intervals $[a_{k},b_{k}]$ meet a given compact set, and no two of the
intervals $(a_{k},b_{k})$ overlap. Hence the product in
\eqref{eqn:interlacing} converges absolutely and uniformly on compact sets
containing no zero of $P$. Its poles are simple and are zeros of $P$, so
$Q$ is a real entire function. For $y > 0$ the imaginary part of the $k$th
integral is the angle subtended at $z$ by the segment $[a_{k},b_{k}]$, and
\[
  \sum_{k \in \Z}\int_{a_{k}}^{b_{k}}\frac{y\,dt}{(t - x)^{2} + y^{2}}
  \leq \int_{\R}\frac{y\,dt}{(t - x)^{2} + y^{2}} = \pi.
\]
Thus $Q(z)/P(z)$ has an argument in $[0,\pi]$, and so
$\im(Q(z)/P(z)) \geq 0$ for $y > 0$. By Proposition~\ref{prop:admissible},
$Q$ is admissible for $P$.

When $a_{k} < b_{k} < a_{k + 1}$ for every $k$, this is one direction of a
theorem of Krein, and the argument with the angles is that of
Levin~\cite[Ch.~VII, Thm.~1, pp.~308--309]{Levin1980}. By the other
direction of the theorem, every real meromorphic function that maps the
open upper half-plane into itself, and whose poles are unbounded above and
below, is a product of this kind, formed with its zeros and poles.

The choices $b_{k} = a_{k}$ and $b_{k} = a_{k + 1}$ are also useful. They
cancel the pole of $Q/P$ at $a_{k}$ or at $a_{k + 1}$, so the weight there
is $0$. This occurs in Example~\ref{ex:sinc}. The numbers $b_{k}$ do not
show directly how large the defect of $P + iQ$ is. However, for partners
of positive defect the weights determine the defect, as we will see in
\S\ref{sec:criterion}.

\subsection{Partners with positive defect}

The next lemma characterizes the partners of defect at least $\lambda$ by
an inequality for the quotient $Q/P$. We will use this inequality to take
limits and averages of partners.

\begin{lemma} \label{lem:disk}
  Let $\lambda > 0$, let $Q$ be a real entire function, and let $M = Q/P$.
  Then $Q$ is admissible for $P$ and satisfies $d(P + iQ) \geq \lambda$ if
  and only if
  \begin{equation} \label{eqn:disk}
    |M(z) - i| \leq e^{-2\lambda y}|M(z) + i|
    \quad\text{for } y > 0.
  \end{equation}
  Furthermore, every function $M$ that satisfies \eqref{eqn:disk} also
  satisfies
  \begin{equation} \label{eqn:Mminusi}
    |M(z) - i| \leq \frac{2}{e^{2\lambda y} - 1}
    \quad\text{for } y > 0.
  \end{equation}
\end{lemma}

\begin{proof}
  Let $\omega = P + iQ$. Since $P$ has no zeros for $y > 0$, the formulas
  \eqref{eqn:omegaM} show that \eqref{eqn:disk} holds if and only if
  $|\omega(z)| \leq e^{-2\lambda y}|\omega^{*}(z)|$ for $y > 0$. If $Q$ is
  admissible, then by Proposition~\ref{prop:levin} this inequality says
  that $d(\omega) \geq \lambda$. It remains to show that \eqref{eqn:disk}
  implies that $Q$ is admissible. Suppose that \eqref{eqn:disk} holds, and
  let $y > 0$. Since $|M(z) - i|$ and $|M(z) + i|$ are not both $0$, we
  have $|M(z) - i| < |M(z) + i|$. This says that $\im M(z) > 0$, and so
  $Q$ is admissible by Proposition~\ref{prop:admissible}.

  Now let $M$ be any function that satisfies \eqref{eqn:disk}. Then
  \[
    |M(z) - i| \leq e^{-2\lambda y}\bigl(|M(z) - i| + 2\bigr)
    \quad\text{for } y > 0.
  \]
  Solving for $|M(z) - i|$ gives \eqref{eqn:Mminusi}. This proves the
  lemma.
\end{proof}

The next corollary describes the quotient $M = Q/P$ when the defect is
positive. Part (c) says that a positive defect is lost if we change the
normalization of the partner.

\begin{corollary} \label{cor:first}
  Let $Q$ be admissible for $P$, let $M = Q/P$ be given by \eqref{eqn:M},
  and suppose that the defect of $\omega = P + iQ$ is positive.
  \begin{enumerate}
    \item[\textup{(a)}] For every $z$ with $y > 0$ we have
      \[
        |M(z) - i| \leq \frac{2}{e^{2d(\omega)y} - 1}.
      \]
      In particular, $M(iy) \to i$ as $y \to \infty$.
    \item[\textup{(b)}] We have $p = 0$.
    \item[\textup{(c)}] Let $A > 0$, and let $B$ be real. Then $AQ + BP$
      is admissible for $P$, and the defect of $P + i(AQ + BP)$ is $0$
      unless $A = 1$ and $B = 0$.
  \end{enumerate}
\end{corollary}

\begin{proof}
  Part (a) follows from Lemma~\ref{lem:disk} with $\lambda = d(\omega)$.

  By (a) the numbers $\im M(iy)$ tend to $1$ as $y \to \infty$. Since
  $0 \leq p \leq \im M(iy)/y$ by \eqref{eqn:imM}, it follows that $p = 0$.
  This proves (b).

  For (c), the quotient $AM + B$ has nonnegative imaginary part for
  $y > 0$, so $AQ + BP$ is admissible by
  Proposition~\ref{prop:admissible}. By (a), $AM(iy) + B - i$ tends to
  $(A - 1)i + B$ as $y \to \infty$. If $A \neq 1$ or $B \neq 0$, then this
  limit is not $0$. So $y^{-1}\log|AM(iy) + B - i| \to 0$, and the defect
  of $P + i(AQ + BP)$ is $0$ by \eqref{eqn:defectM}. This proves the
  corollary.
\end{proof}

When $p = 0$, multiplying all the weights by $A$ and changing the real
constant $q$ in \eqref{eqn:M} replaces $M$ by $AM + B$ for some real $B$.
So by (b) and (c), if the ratios of the weights are prescribed, then at
most one choice of their common scale and of $q$ gives a positive defect.
In particular, for given numbers $b_{k}$ in \eqref{eqn:interlacing} there
is at most one value of $C$ for which the defect is positive.

\subsection{The phase on a zero-free interval}

Now we prove the upper bound in Theorem~\ref{thm:largest}(a). Suppose that
$P$ has no zero on an interval. There $M = Q/P$ is real and finite, so
$\arctan(M(x))$ takes values in an interval of length $\pi$. Its
derivative is the rate of change of the argument of $P + iQ$. The
canonical product gives a lower bound for this rate and hence an upper
bound for the length of the interval.

\begin{lemma} \label{lem:phase}
  Let $Q$ be admissible for $P$, let $\omega = P + iQ$ have the
  representation \eqref{eqn:Hproduct}, and let $M = Q/P$. Then at every
  real $x$ with $P(x) \neq 0$ we have
  \begin{equation} \label{eqn:phase}
    \frac{d}{dx}\arctan(M(x)) = \frac{M'(x)}{1 + M(x)^{2}}
    = \im\frac{\omega'(x)}{\omega(x)}
    = d(\omega) + \sum_{k}\frac{\im\alpha_{k}}{|x - \alpha_{k}|^{2}}.
  \end{equation}
  Consequently, if $d(\omega) > 0$, then $L_{P} \leq \pi/d(\omega)$.
\end{lemma}

\begin{proof}
  We first prove \eqref{eqn:phase}, and then we integrate it over an
  interval that contains no zero of $P$. On such an interval
  $\omega = P(1 + iM)$ has no zeros, and its argument is $\arctan(M(x))$
  modulo $\pi$. Thus
  \[
    \frac{d}{dx}\arctan(M(x)) = \frac{M'(x)}{1 + M(x)^{2}}
    = \im\frac{\omega'(x)}{\omega(x)}.
  \]
  The product in \eqref{eqn:Hproduct} converges uniformly on compact sets,
  so the logarithmic derivative of $\omega$ is the sum of the logarithmic
  derivatives of its factors. The factors that are real on the real axis
  contribute nothing to the imaginary part at $x$. The factor
  $e^{\alpha z + id(\omega)z}$ contributes $d(\omega)$, and each nonreal
  zero $\alpha_{k}$ contributes
  \[
    \im\frac{1}{x - \alpha_{k}}
    = \frac{\im\alpha_{k}}{|x - \alpha_{k}|^{2}}.
  \]
  This proves \eqref{eqn:phase}.

  Now suppose that $d(\omega) > 0$, and let $s_{1} < s_{2}$ be real
  numbers such that the interval $[s_{1}, s_{2}]$ contains no zero of $P$.
  Every term of the series in \eqref{eqn:phase} is nonnegative because
  $\im\alpha_{k} \geq 0$. So the derivative of $\arctan(M(x))$ is at least
  $d(\omega)$ on $[s_{1}, s_{2}]$, and integration gives
  \[
    d(\omega)(s_{2} - s_{1})
    \leq \arctan(M(s_{2})) - \arctan(M(s_{1})) < \pi.
  \]
  Taking the supremum of the lengths of these intervals gives
  $L_{P} \leq \pi/d(\omega)$. This proves the lemma.
\end{proof}

Taking the supremum over admissible $Q$ gives $d_{\max}(P) \leq \pi/L_{P}$
when $L_{P} < \infty$. This proves the upper bound in
Theorem~\ref{thm:largest}(a). If $d_{\max}(P) > 0$, then some partner of
$P$ has positive defect, and the lemma shows that the distinct zeros of
$P$ have bounded gaps. To prove the converse we must construct a partner
of positive defect from the locations of the zeros.

\subsection{Zero sets that contain an arithmetic progression}

We first construct partners of positive defect in a special case. The next
corollary gives an explicit partner with positive defect whenever the
zeros of $P$ contain an arithmetic progression.

\begin{corollary} \label{cor:progression}
  Suppose that there are a real number $s$ and a number $\ell > 0$ such
  that $s + j\ell$ is a zero of $P$ for every $j \in \Z$. Then the
  function
  \[
    Q(z) = -P(z)\cot\Bigl(\frac{\pi(z - s)}{\ell}\Bigr)
  \]
  is admissible for $P$, and the defect of $\omega = P + iQ$ is
  $\pi/\ell$.
\end{corollary}

\begin{proof}
  Since the zeros of $\sin(\pi(z - s)/\ell)$ are simple and are zeros of
  $P$, we can write
  \[
    P(z) = R(z)\sin\Bigl(\frac{\pi(z - s)}{\ell}\Bigr) \quad\text{and}\quad
    Q(z) = -R(z)\cos\Bigl(\frac{\pi(z - s)}{\ell}\Bigr),
  \]
  where $R$ is real entire and has only real zeros. The reason for this
  choice of $Q$ is that the factor $R$ cancels in the quotient of $\omega$
  and $\omega^{*}$. For $y > 0$ we have
  \[
    \omega(z) = -iR(z)e^{i\pi(z - s)/\ell} \quad\text{and}\quad
    \frac{\omega(z)}{\omega^{*}(z)} = -e^{2\pi i(z - s)/\ell}.
  \]
  Thus $|\omega(z)/\omega^{*}(z)| = e^{-2\pi y/\ell} < 1$ for $y > 0$. By
  \eqref{eqn:difference}, $\im(Q(z)/P(z)) > 0$ there. Hence $Q$ is
  admissible by Proposition~\ref{prop:admissible}, and
  \eqref{eqn:defectlimit} gives $d(\omega) = \pi/\ell$. This proves the
  corollary.
\end{proof}

\begin{example}[The cosine] \label{ex:cosine}
  Let $P(z) = \cos(z)$. Its zeros are $a_{k} = \pi/2 + k\pi$ with
  $k \in \Z$, and $L_{P} = \pi$. Let $A > 0$ and $Q(z) = A\sin(z)$, so
  that $M(z) = A\tan(z)$. Since $\tan(z) = -\cot(z - \pi/2)$, the proof of
  Corollary~\ref{cor:progression} shows that $M$ has positive imaginary
  part in the open upper half-plane. So $Q$ is admissible for $P$ by
  Proposition~\ref{prop:admissible}. By Corollary~\ref{cor:weights}(a) its
  weights are $c_{k} = -\pi Q(a_{k})/P'(a_{k}) = \pi A$. Since
  $M(iy) = iA\tanh(y)$, formula \eqref{eqn:defectM} shows that the defect
  of $\omega_{A}(z) = \cos(z) + iA\sin(z)$ is $1$ if $A = 1$ and $0$
  otherwise. Since $d_{\max}(P) \leq \pi/L_{P} = 1$ by
  Lemma~\ref{lem:phase}, we have $d_{\max}(P) = 1$.

  Thus the defect of $\omega_{A}$ is not a continuous function of $A$. To
  see what happens as $A \to 1$, we write
  \[
    \omega_{A}(z) = \frac{(1 + A)e^{iz} + (1 - A)e^{-iz}}{2}.
  \]
  For $A \neq 1$ the zeros of $\omega_{A}$ lie on the line
  $y = \frac{1}{2}\log((A + 1)/|A - 1|)$. For example, if $A > 1$ and
  $A = \coth(a)$ with $a > 0$, then
  $\omega_{A}(z) = \sinh(a + iz)/\sinh(a)$, and its zeros are the points
  $k\pi + ia$. As $A \to 1$ the zeros move to infinity in the upper
  half-plane, and for $A = 1$ we have $\omega_{A}(z) = e^{iz}$, which has
  no zeros. The defect accounts for the missing zeros in the following
  sense. For $\omega_{A}$ we have $M(x) = A\tan(x)$, and the second member
  of \eqref{eqn:phase} is $A/(\cos^{2}(x) + A^{2}\sin^{2}(x))$, which is
  continuous in $A$. By \eqref{eqn:phase}, for $A \neq 1$ it is the sum
  over the zeros of $\omega_{A}$, and for $A = 1$ it is the defect.
\end{example}

\begin{example}[The function $\sin(z)/z$] \label{ex:sinc}
  Let $P(z) = \sin(z)/z$, with $P(0) = 1$. The zeros of $P$ are the points
  $k\pi$ with $k \neq 0$, so $L_{P} = 2\pi$. The zeros $(2j + 1)\pi$ with
  $j \in \Z$ form an arithmetic progression with difference $2\pi$. By
  Corollary~\ref{cor:progression}, the function
  \[
    Q(z) = -P(z)\cot\Bigl(\frac{z - \pi}{2}\Bigr)
    = P(z)\tan\Bigl(\frac{z}{2}\Bigr) = \frac{1 - \cos(z)}{z}
  \]
  is admissible for $P$, and
  \[
    P(z) + iQ(z) = \frac{i(1 - e^{iz})}{z}
  \]
  has defect $1/2$. Since $d_{\max}(P) \leq \pi/L_{P} = 1/2$ by
  Lemma~\ref{lem:phase}, we have $d_{\max}(P) = 1/2$. The weights of $Q$
  are $2\pi$ at the odd multiples of $\pi$ and $0$ at the nonzero even
  multiples.
\end{example}

For a general zero set with bounded gaps there need not be an arithmetic
progression of zeros. In \S\ref{sec:limits} we will show how to take
limits of partners. Then, in \S\ref{sec:largest}, we will repeat larger
and larger finite sets of consecutive zeros of $P$ periodically and use
the resulting arithmetic progressions.

\section{Limits of partners} \label{sec:limits}

In this section we show how to take limits of partners. Then we prove
parts (b) and (c) of Theorem~\ref{thm:largest}.

By Lemma~\ref{lem:disk} a real entire function $Q$ is a partner of $P$
with defect at least $\lambda > 0$ if and only if the quotient $M = Q/P$
satisfies \eqref{eqn:disk}. For each $z$ with $y > 0$, the values
permitted by \eqref{eqn:disk} form a closed disk. In fact, squaring both
sides and completing the square gives
\[
  \bigl|M(z) - i\coth(2\lambda y)\bigr|
  \leq \frac{1}{\sinh(2\lambda y)}.
\]
The disk is bounded and convex. Because it is bounded, we will be able to
take limits. Because it is convex, we will be able to average translates
when the zero set is periodic.

We will take limits of partners three times. To show that the largest
defect is attained, we take a sequence of partners whose defects approach
the supremum. For periodic zero sets we take a limit of averages of
translates. To prove the lower bound in Theorem~\ref{thm:largest}(a), we
construct quotients by repeating a finite set of zeros periodically. In
this last application some poles may occur where $P$ does not vanish, but
they move out of every bounded interval. Thus we require only that on each
given disk $P$ eventually cancels every pole.

The main step is to bound $Q = PM$ on a disk when we know only that $M$
satisfies \eqref{eqn:disk} and that $P$ cancels its poles there. The
estimate \eqref{eqn:Mminusi} controls $M$ away from the real axis, but its
right side grows like $1/(\lambda y)$ as $y$ decreases to $0$. On a circle
centered at the origin the difficulty occurs at just two points. We
multiply by a polynomial vanishing at those points, use the maximum
modulus principle, and then divide by the same polynomial on a smaller
disk. The choice of the polynomial is suggested by the identity
$S^{2} - z^{2} = z(\bar{z} - z)$ on $|z| = S$.

\begin{lemma} \label{lem:limit}
  Let $P \in \LP$ and let the positive numbers $\lambda_{j}$ tend to
  $\lambda > 0$. For each $j$ let $M_{j}$ be a real meromorphic function
  on $\C$, analytic for $y > 0$, satisfying \eqref{eqn:disk} with
  $M = M_{j}$ and $\lambda = \lambda_{j}$. Suppose that for each $S > 0$
  and all sufficiently large $j$, the poles of $M_{j}$ in $[-S,S]$ are
  simple and are zeros of $P$. Then a subsequence of the products $PM_{j}$
  converges uniformly on compact sets to a function $Q$ admissible for $P$
  with $d(P + iQ) \geq \lambda$. Here, on each compact set, we disregard
  the finitely many products that have poles there.
\end{lemma}

\begin{proof}
  We first bound the products $PM_{j}$ on each disk, and then we apply
  Montel's theorem. We may discard finitely many terms so that
  $\lambda_{j} \geq \lambda/2$. By \eqref{eqn:Mminusi}, the inequality
  $e^{t} - 1 \geq t$ for $t \geq 0$, and the equation
  $M_{j}(\bar{z}) = \overline{M_{j}(z)}$, we have
  \[
    |M_{j}(z)| \leq 1 + \frac{2}{\lambda|y|} \quad\text{for } y \neq 0.
  \]
  Let $0 < R < S$. For all sufficiently large $j$ the product $PM_{j}$ is
  analytic on a neighborhood of $|z| \leq S$, since $P$ cancels every pole
  there. On $|z| = S$ we have
  \[
    |S^{2} - z^{2}| = |z(\bar{z} - z)| = 2S|y|.
  \]
  Therefore, multiplication by $S^{2} - z^{2}$ gives the bound
  \[
    |(S^{2} - z^{2})P(z)M_{j}(z)|
    \leq 2S(S + 2/\lambda)\max_{|w| = S}|P(w)|
  \]
  on the entire circle, including the points $S$ and $-S$. By the maximum
  modulus principle the bound also holds inside the circle. Since
  $|S^{2} - z^{2}| \geq S^{2} - R^{2}$ for $|z| \leq R$, we obtain
  \[
    \max_{|z| \leq R}|P(z)M_{j}(z)|
    \leq \frac{2S(S + 2/\lambda)}{S^{2} - R^{2}}\max_{|w| = S}|P(w)|.
  \]

  Next we apply Montel's theorem~\cite[Thm.~14.6, p.~282]{Rudin1987} on
  successively larger disks, discarding finitely many terms on each disk.
  A diagonal subsequence of the products converges uniformly on compact
  sets to a real entire function $Q$. Since $P$ has no zeros for $y > 0$,
  the corresponding quotients converge there to $Q/P$. Passing to the
  limit in the disk inequality gives \eqref{eqn:disk} for $M = Q/P$. Hence
  $Q$ is admissible and $d(P + iQ) \geq \lambda$ by Lemma~\ref{lem:disk}.
  This proves the lemma.
\end{proof}

We can now prove that the largest defect is attained.

\begin{proof}[Proof of Theorem~\ref{thm:largest}(b) and (c)]
  We first prove (b). By Lemma~\ref{lem:phase} the supremum $d_{\max}(P)$
  is finite. If $d_{\max}(P) = 0$, then every partner attains the maximum.
  In particular, we may take $Q = 0$.

  Now suppose that $d_{\max}(P) > 0$, and let $Q_{j}$ be a sequence of
  partners for which the numbers $\lambda_{j} = d(P + iQ_{j})$ tend to
  $d_{\max}(P)$. After discarding finitely many terms we may suppose that
  every $\lambda_{j}$ is positive. By Proposition~\ref{prop:admissible},
  the poles of $M_{j} = Q_{j}/P$ are simple and are zeros of $P$. By
  Lemma~\ref{lem:disk}, the quotients satisfy \eqref{eqn:disk} with
  $\lambda = \lambda_{j}$. Lemma~\ref{lem:limit} gives a subsequence of
  the $Q_{j}$ converging uniformly on compact sets to a partner $Q$ with
  $d(P + iQ) \geq d_{\max}(P)$. By the definition of the supremum, $Q$ is
  a maximizing partner. This proves (b).

  Next we prove (c). By Lemma~\ref{lem:representation}, there is a
  function $h$ as in (c) if and only if there is a partner $Q$ with
  $d(P + iQ) \geq \lambda$. If there is such a partner, then
  $\lambda \leq d_{\max}(P)$. Conversely, suppose that
  $\lambda \leq d_{\max}(P)$. By (b) there is a maximizing partner, and
  its defect is at least $\lambda$. This proves (c).
\end{proof}

\section{Periodic zeros} \label{sec:periodic}

Suppose that the distinct zeros of $P$ form a nonempty periodic set of
period $T$. This set is a union of arithmetic progressions with difference
$T$, and each of them gives a partner of defect $\pi/T$ by
Corollary~\ref{cor:progression}. In this section we determine how much we
can gain by using several progressions together. For $y > 0$ the geometric
series gives
\begin{equation} \label{eqn:cotseries}
  -\cot\Bigl(\frac{\pi(z - a)}{T}\Bigr)
  = i\,\frac{1 + e^{2\pi i(z - a)/T}}{1 - e^{2\pi i(z - a)/T}}
  = i\Bigl(1 + 2\sum_{l = 1}^{\infty}e^{2\pi il(z - a)/T}\Bigr)
\end{equation}
for real $a$. In a weighted average the constant term is still $i$. The
coefficient of $e^{2\pi iz/T}$ depends on the positions of the
progressions. If it vanishes, then the average approaches $i$ at least
twice as fast. The following theorem shows how successive cancellations
determine the largest defect. The multiplicities of the zeros need not
repeat.

\begin{theorem} \label{thm:periodic}
  Let $P \in \LP$ and $T > 0$, and suppose that the set of zeros of $P$ is
  nonempty and is unchanged by translation by $T$. Let
  $a_{0} < a_{1} < \cdots < a_{N - 1}$ be the distinct zeros of $P$ in
  $[0, T)$. For nonnegative numbers $c_{0}, \ldots, c_{N - 1}$ and
  integers $n \geq 0$ let
  \[
    \gamma_{n} = \sum_{k = 0}^{N - 1}c_{k}e^{-2\pi in a_{k}/T}.
  \]
  Then there is a largest integer $m \geq 0$ for which there are
  nonnegative numbers $c_{0}, \ldots, c_{N - 1}$ such that
  $\gamma_{0} = T$ and $\gamma_{n} = 0$ for $1 \leq n \leq m$. We have
  $m \leq N - 1$ and
  \[
    d_{\max}(P) = \frac{\pi(m + 1)}{T}.
  \]
  Furthermore, if $c_{0}, \ldots, c_{N - 1}$ are such numbers for this
  $m$, then the function
  \[
    Q(z) = -\frac{1}{T}P(z)\sum_{k = 0}^{N - 1}c_{k}
      \cot\Bigl(\frac{\pi(z - a_{k})}{T}\Bigr)
  \]
  is admissible for $P$ and satisfies $d(P + iQ) = d_{\max}(P)$.
\end{theorem}

We call the numbers $\gamma_{n}$ with $n \geq 1$ the \textit{moments} of
the weights. For a given $m$ the conditions on $c_{0}, \ldots, c_{N - 1}$
are finitely many real linear equations and inequalities, and linear
programming decides whether they have a solution. Since $m \leq N - 1$, we
can find the largest $m$ by considering finitely many cases. The condition
for $m \geq 1$ is that the origin belongs to the convex hull of the points
$e^{-2\pi i a_{k}/T}$. For example, if $N = 2$, then the line segment
joining the two points contains the origin if and only if they are
antipodal, that is, if and only if $a_{1} - a_{0} = T/2$. In that case
only equal weights give a vanishing first moment, and
$d_{\max}(P) = 2\pi/T$. Otherwise, $d_{\max}(P) = \pi/T$, and the second
progression does not increase the largest defect.

We will use trigonometric polynomials to describe the moment conditions. A
\textit{trigonometric polynomial of degree at most} $n$ is a linear
combination with complex coefficients of the functions $e^{ikt}$ with
$|k| \leq n$. It is \textit{real} if its values at the real numbers $t$
are real. We write
\[
  \langle U\rangle = \frac{1}{2\pi}\int_{0}^{2\pi}U(t)\,dt
\]
for the mean of a trigonometric polynomial $U$. Since the $c_{k}$ are
real, if a moment vanishes, then so does its conjugate. Thus the
conditions on $\gamma_{0},\ldots,\gamma_{m}$ hold if and only if
\begin{equation} \label{eqn:meanidentity}
  \frac{1}{T}\sum_{k = 0}^{N - 1}c_{k}U\Bigl(\frac{2\pi a_{k}}{T}\Bigr)
  = \langle U\rangle
\end{equation}
for every trigonometric polynomial $U$ of degree at most $m$. The same
equivalence holds for every nonnegative integer in place of $m$ and for
arbitrary real numbers in place of $a_{0}, \ldots, a_{N - 1}$.

Before we prove the theorem, we determine how fast an average of negative
cotangents approaches $i$. We do not assume that all the poles of the
average are zeros of $P$, because we will also apply the following lemma
in \S\ref{sec:largest} to averages that have some poles where $P$ does not
vanish.

\begin{lemma} \label{lem:cotangents}
  Let $T > 0$, and let $a_{0}, \ldots, a_{N - 1}$ be real numbers, no two
  of which differ by a multiple of $T$. Let $c_{0}, \ldots, c_{N - 1}$ be
  nonnegative numbers with sum $T$, let $\gamma_{n}$ be the sums defined
  in Theorem~\ref{thm:periodic}, and let
  \begin{equation} \label{eqn:cotaverage}
    M_{1}(z) = -\frac{1}{T}\sum_{k = 0}^{N - 1}c_{k}
      \cot\Bigl(\frac{\pi(z - a_{k})}{T}\Bigr).
  \end{equation}
  Then there is a first positive index $j$ with $\gamma_{j} \neq 0$, and
  $j \leq N$. For $\lambda > 0$ the function $M = M_{1}$ satisfies
  \eqref{eqn:disk} if and only if $\lambda \leq \pi j/T$.
\end{lemma}

\begin{proof}
  The trigonometric polynomial
  \[
    \prod_{k = 0}^{N - 1}
      \biggl(1 - \cos\Bigl(t - \frac{2\pi a_{k}}{T}\Bigr)\biggr)
  \]
  has degree $N$, vanishes at the angles $2\pi a_{k}/T$, and has positive
  mean. So for this polynomial the left side of \eqref{eqn:meanidentity}
  minus the right side is negative. Since $\gamma_{0} = T$, this
  difference is a linear combination of the moments
  $\gamma_{1}, \ldots, \gamma_{N}$ and their conjugates. Hence at least
  one of these moments is not $0$. Thus $j$ exists and $j \leq N$.

  Write $\zeta = e^{2\pi iz/T}$. By \eqref{eqn:cotseries},
  \[
    M_{1}(z) = i + \frac{2i}{T}\sum_{n = j}^{\infty}\gamma_{n}\zeta^{n}
    \quad\text{for } y > 0.
  \]
  Each negative cotangent has positive imaginary part for $y > 0$, since
  $\re((1 + w)/(1 - w)) = (1 - |w|^{2})/|1 - w|^{2}$ for $|w| < 1$. Thus
  $\im M_{1}(z) > 0$ there. The series gives a function of $\zeta$
  analytic throughout the unit disk. Consequently,
  \[
    B(\zeta) = \frac{M_{1}(z) - i}{M_{1}(z) + i}
  \]
  extends analytically to the unit disk with a zero of order $j$ at $0$.
  Since $\im M_{1}(z) > 0$ for $y > 0$, we have $|B(\zeta)| < 1$. Applying
  Schwarz's lemma~\cite[Thm.~12.2, p.~254]{Rudin1987} successively to
  $B(\zeta)/\zeta^{l}$ for $0 \leq l < j$ gives
  \[
    |B(\zeta)| \leq |\zeta|^{j} = e^{-2\pi jy/T}.
  \]
  Thus $M_{1}$ satisfies \eqref{eqn:disk} when $0 < \lambda \leq \pi j/T$.

  Conversely, suppose that $M_{1}$ satisfies \eqref{eqn:disk} for some
  $\lambda > 0$. Then $|B(\zeta)| \leq |\zeta|^{\lambda T/\pi}$, and so
  $\log|B(\zeta)|/\log|\zeta| \geq \lambda T/\pi$ for all sufficiently
  small $\zeta \neq 0$. Since $B(\zeta)/\zeta^{j} \to \gamma_{j}/T \neq 0$
  as $\zeta \to 0$, this quotient of logarithms tends to $j$. Hence
  $\lambda T/\pi \leq j$. This proves the lemma.
\end{proof}

\begin{proof}[Proof of Theorem~\ref{thm:periodic}]
  We first show that the function $Q$ in the theorem is a partner of $P$
  with defect $\pi(m + 1)/T$. Then we show that no partner has a larger
  defect.

  The condition for $m = 0$ holds with $c_{k} = T/N$. By
  Lemma~\ref{lem:cotangents} the moments $\gamma_{1}, \ldots, \gamma_{N}$
  do not all vanish for any choice of nonnegative numbers $c_{k}$ with sum
  $T$. Thus $m$ exists and $0 \leq m \leq N - 1$.

  Take any nonnegative $c_{k}$ with sum $T$, and let $M_{1}$ and $j$ be as
  in Lemma~\ref{lem:cotangents}. The poles of $M_{1}$ are simple and are
  zeros of $P$, so $PM_{1}$ is real entire. By Lemmas~\ref{lem:disk}
  and~\ref{lem:cotangents}, the function $PM_{1}$ is admissible for $P$,
  and the defect of $P + iPM_{1}$ is exactly $\pi j/T$. Choosing weights
  for the largest $m$ gives $j = m + 1$. So the function $Q$ in the
  theorem is admissible and gives the defect $\pi(m + 1)/T$.

  Now let $Q$ be any partner giving defect $d > 0$, and let $M = Q/P$.
  Although the pole locations are restricted to a periodic set, the
  residues need not repeat. We first obtain a periodic quotient giving
  defect at least $d$. Consider the averages
  \[
    A_{n}(z) = \frac{1}{n}\sum_{l = 0}^{n - 1}M(z + lT).
  \]
  For each $y > 0$ all the numbers $M(z + lT)$ lie in the same disk
  \eqref{eqn:disk} with $\lambda = d$. Their average lies in this disk by
  convexity. Every pole of $A_{n}$ is simple and is a zero of $P$. By
  Lemma~\ref{lem:limit} a subsequence of $PA_{n}$ converges uniformly on
  compact sets to a partner $R$ giving defect at least $d$. For $y > 0$
  the corresponding averages converge to $R/P$. Since
  \[
    A_{n}(z + T) - A_{n}(z) = \frac{M(z + nT) - M(z)}{n}
  \]
  and the numerator is bounded by the diameter of the disk, $R/P$ has
  period $T$ in the upper half-plane and hence throughout $\C$.

  Next we show that $R/P$ is a function of the form
  \eqref{eqn:cotaverage}. Let $c_{k}$ be $-\pi$ times the residue of $R/P$
  at $a_{k}$, allowing $c_{k} = 0$. These numbers are weights of the
  partner $R$ by Corollary~\ref{cor:weights}(a), so they are nonnegative.
  Let $M_{1}$ be the function \eqref{eqn:cotaverage} with these weights.
  We do not yet know the sum of the weights. At every translate of $a_{k}$
  by a multiple of $T$ the cotangent sum has residue $-c_{k}/\pi$. Thus
  $R/P - M_{1}$ is entire and periodic. By \eqref{eqn:Mminusi} and
  \eqref{eqn:cotseries},
  \[
    \frac{R(z)}{P(z)} - M_{1}(z) \longrightarrow
    i\Bigl(1 - \frac{1}{T}\sum_{k = 0}^{N - 1}c_{k}\Bigr)
    \quad\text{as } y \to \infty
  \]
  uniformly in $x$. By reflection the difference is also bounded when $-y$
  is sufficiently large. In the remaining strip it is bounded by
  periodicity and continuity. By Liouville's theorem it is constant. This
  constant is real, and the displayed limit is purely imaginary. Hence the
  constant is $0$ and the sum of the weights is $T$.

  Thus $R = PM_{1}$, and the defect of $P + iR$ is $\pi j/T$, where $j$ is
  the first positive index with $\gamma_{j} \neq 0$. By the definition of
  $m$ we have $j - 1 \leq m$. Therefore,
  $d \leq d(P + iR) \leq \pi(m + 1)/T$. Since the function $Q$ in the
  theorem gives the defect $\pi(m + 1)/T$, this is the largest defect.
  This proves the theorem.
\end{proof}

\section{The lower gap bound} \label{sec:largest}

In this section we complete the proof of Theorem~\ref{thm:largest} by
proving the lower bound in part (a). Suppose that $L_{P} < \infty$. Take
consecutive zeros of $P$ in an interval of length $T$ whose endpoints are
zeros. If we identify the endpoints and scale the interval to a circle of
circumference $2\pi$, then the angular gaps are at most $2\pi L_{P}/T$. To
obtain a defect of at least $\pi/(2L_{P})$ from the cotangents, we would
like the first $\lfloor T/(2L_{P})\rfloor$ moments to vanish. Thus we need
to know that if the angular gaps are at most $\pi/n$, then we can choose
nonnegative weights of sum $1$ so that the first $n$ moments vanish. We
will prove this in Lemma~\ref{lem:circlenodes}.

\subsection{The mean of a trigonometric polynomial}

The use of convex hulls to study trigonometric moments is classical (see
Carath\'eodory~\cite[\S5, pp.~109--110]{Caratheodory1907} and
Schm\"udgen~\cite[\S11.4, p.~266]{Schmudgen2017}). To see which property
of a trigonometric polynomial we need, consider the prescribed points on
the circle, which we call the nodes. There are nonnegative weights of sum
$1$ that integrate exactly the functions $\cos(jt)$ and $\sin(jt)$ with
$1 \leq j \leq n$ if and only if the origin is a convex combination of the
vectors obtained by evaluating these $2n$ functions at each node. Let $u$
be the point of the convex hull of these vectors that is closest to the
origin. In the proof of Lemma~\ref{lem:circlenodes} we will use $u$ to
construct a real trigonometric polynomial of degree at most $n$ that has
mean $-|u|^{2}$ and is nonnegative at every node. The following lemma
shows that the mean of such a polynomial is nonnegative when every gap has
length at most $\pi/n$. Hence $u = 0$ in this case. The polynomials
$-\cos(nt) - \epsilon$ for small $\epsilon > 0$ show why the length
$\pi/n$ occurs here. They have negative mean, and the intervals on which
they are negative are only slightly longer than $\pi/n$.

\begin{lemma} \label{lem:positivemean}
  Let $n$ be a positive integer, and let $U$ be a real trigonometric
  polynomial of degree at most $n$. Suppose that every open interval on
  which $U$ is negative has length at most $\pi/n$. Then
  $\langle U\rangle \geq 0$.
\end{lemma}

\begin{proof}
  For real $s$ let
  \[
    B_{s}(t) = \cos\Bigl(\frac{\pi}{2n}\Bigr) - \cos(t - s).
  \]
  We will first show that $U$ is a sum of nonnegative multiples of
  products of at most $n$ of the functions $B_{s}$. Then we will calculate
  the mean of each product and show that it is nonnegative.

  We keep $n$ fixed and proceed by induction on the degree $d$ of $U$,
  allowing at most $d$ factors in each product. A constant satisfying the
  hypothesis is nonnegative, and we take the empty product to be $1$. Now
  suppose that $1 \leq d \leq n$.

  If $U$ takes negative values, then we choose a component $(s - h,s + h)$
  of the set on which $U$ is negative. Since this interval has length at
  most $\pi/n$, we have $0 < h \leq \pi/(2n)$, and
  $U(s - h) = U(s + h) = 0$. In this case let $r = 0$. If $U$ is
  nonnegative, then we choose $s$ where $U$ takes its minimum, and we let
  $r = U(s)$ and $h = 0$. In this case $U - r$ has a zero of order at
  least $2$ at $s$.

  In either case we can write
  \[
    U(t) - r = \bigl(\cos(h) - \cos(t - s)\bigr)W(t),
  \]
  where $W$ is a real trigonometric polynomial of degree at most $d - 1$.
  To see this, we regard $e^{idt}(U(t) - r)$ as a polynomial in $e^{it}$
  of degree at most $2d$. The quadratic polynomial
  \[
    e^{it}\bigl(\cos(h) - \cos(t - s)\bigr)
    = -\frac{e^{-is}}{2}
      \bigl(e^{it} - e^{i(s - h)}\bigr)\bigl(e^{it} - e^{i(s + h)}\bigr)
  \]
  divides this polynomial. For $h > 0$ the two roots correspond to the
  endpoints of the chosen interval, and they are distinct because
  $2h \leq \pi/n < 2\pi$. For $h = 0$ the polynomial $e^{idt}(U(t) - r)$
  has a zero of order at least $2$ at $e^{is}$ since
  $U(s) - r = U'(s) = 0$ and the derivative of $e^{it}$ does not vanish.
  The quotient has degree at most $2d - 2$. Dividing it by $e^{i(d - 1)t}$
  gives $W(t)$, which is real by the factorization and continuity.

  Next we show that $W$ satisfies the hypothesis of the lemma. If $h > 0$,
  then both $U(t)$ and $\cos(h) - \cos(t - s)$ are negative on
  $(s - h,s + h)$. Hence $W$ is positive there and nonnegative at the
  endpoints by continuity. Outside this closed interval and its translates
  by multiples of $2\pi$, the function $\cos(h) - \cos(t - s)$ is
  positive. Thus $W$ can be negative only where $U$ is negative. If
  $h = 0$, then $W$ is nonnegative everywhere. In either case every open
  interval on which $W$ is negative has length at most $\pi/n$.

  Now
  \[
    U(t) = r
      + \biggl(\cos(h) - \cos\Bigl(\frac{\pi}{2n}\Bigr)\biggr)W(t)
      + B_{s}(t)W(t).
  \]
  Since $0 \leq h \leq \pi/(2n)$, we have $\cos(h) \geq \cos(\pi/(2n))$.
  Also $r \geq 0$. Thus the induction hypothesis applied to $W$ gives the
  desired representation of $U$.

  It remains to calculate the means. The empty product has mean $1$. To
  calculate the mean of a product of $m$ factors, where $1 \leq m \leq n$,
  let
  \[
    V(t) = \prod_{j = 1}^{m}\sin\Bigl(\frac{t - s_{j}}{2}\Bigr)
      = \sum_{k = 0}^{m}b_{k}e^{i(k - m/2)t}.
  \]
  The choice of $\cos(\pi/(2n))$ in each factor enables us to express the
  product in terms of two translates of $V$. By the formula for the
  difference of two cosines,
  \[
    \prod_{j = 1}^{m}B_{s_{j}}(t)
      = 2^{m}V\Bigl(t + \frac{\pi}{2n}\Bigr)V\Bigl(t - \frac{\pi}{2n}\Bigr).
  \]
  Since $V$ is real on the real axis, we may replace $V(t - \pi/(2n))$ by
  its complex conjugate. Only the terms with equal indices in the two sums
  contribute to the mean, since the differences of the frequencies are
  integers even when $m$ is odd. Taking real parts gives
  \[
    \biggl\langle\prod_{j = 1}^{m}B_{s_{j}}(t)\biggr\rangle
      = 2^{m}\sum_{k = 0}^{m}|b_{k}|^{2}\cos\Bigl(\frac{(2k - m)\pi}{2n}\Bigr).
  \]
  Since $|2k - m| \leq m \leq n$, the argument of each cosine lies in
  $[-\pi/2,\pi/2]$. Thus each summand is nonnegative. Hence each of the
  products has nonnegative mean, and so does $U$. This proves the lemma.
\end{proof}

The next lemma gives the quadrature formula on the circle.

\begin{lemma} \label{lem:circlenodes}
  Let $n$ and $m$ be positive integers, and let
  $\theta_{1} < \theta_{2} < \cdots < \theta_{m} < \theta_{1} + 2\pi$ be
  real numbers such that
  \[
    \theta_{j + 1} - \theta_{j} \leq \frac{\pi}{n}
    \quad\text{for } 1 \leq j < m \quad\text{and}\quad
    \theta_{1} + 2\pi - \theta_{m} \leq \frac{\pi}{n}.
  \]
  Then there are nonnegative numbers $w_{1}, \ldots, w_{m}$ with sum $1$
  such that
  \[
    \sum_{j = 1}^{m}w_{j}U(\theta_{j}) = \langle U\rangle
  \]
  for every trigonometric polynomial $U$ of degree at most $n$.
\end{lemma}

\begin{proof}
  We call the numbers $\theta_{j}$ the nodes. Let
  \[
    v(t) = (\cos(t),\sin(t),\ldots,\cos(nt),\sin(nt)).
  \]
  Among all nonnegative numbers $w_{1}, \ldots, w_{m}$ with sum $1$,
  choose those for which the vector
  \[
    u = \sum_{j = 1}^{m}w_{j}v(\theta_{j})
  \]
  has minimum length. Such a choice exists by compactness. We will show
  that $u = 0$. For each $j$ and for $0 \leq s \leq 1$, the point
  $(1 - s)u + sv(\theta_{j})$ is also a convex combination of the vectors
  $v(\theta_{1}), \ldots, v(\theta_{m})$. Thus the derivative of its
  squared length at $s = 0$ is nonnegative. This gives
  $u\cdot v(\theta_{j}) \geq |u|^{2}$.

  Hence the real trigonometric polynomial $U(t) = u\cdot v(t) - |u|^{2}$
  of degree at most $n$ is nonnegative at every node. It has period
  $2\pi$, so it is also nonnegative at the translates of the nodes by
  multiples of $2\pi$. The gaps between consecutive nodes, including the
  gap between $\theta_{m}$ and $\theta_{1} + 2\pi$, are at most $\pi/n$.
  Every open interval on which $U$ is negative lies in one of these gaps
  or in a translate of one of them, so its length is at most $\pi/n$. By
  Lemma~\ref{lem:positivemean},
  \[
    0 \leq \langle U\rangle = -|u|^{2}.
  \]
  Thus $u = 0$, and the weights $w_{j}$ give the mean of $1$, $\cos(kt)$,
  and $\sin(kt)$ for $1 \leq k \leq n$. Every trigonometric polynomial of
  degree at most $n$ is a linear combination of these $2n + 1$ functions
  with complex coefficients. This proves the lemma.
\end{proof}

\subsection{Proof of the lower bound}

To pass to the limit, we need an inequality that holds with the same
$\lambda$ for every period. Lemma~\ref{lem:cotangents} gives such an
inequality because its proof uses Schwarz's lemma. If we estimated the
series in \eqref{eqn:cotseries} term by term instead, then we would obtain
the factor $1/(1 - e^{-2\pi y/T})$, which is unbounded as $T$ increases.

\begin{lemma} \label{lem:lowerbound}
  Let $P \in \LP$, and suppose that $L_{P} < \infty$. Then there is a
  function $Q$, admissible for $P$, such that the defect of $P + iQ$ is at
  least $\pi/(2L_{P})$.
\end{lemma}

\begin{proof}
  We will apply Lemma~\ref{lem:limit} to sums of cotangents with longer
  and longer periods. Since $L_{P} < \infty$, the zeros of $P$ are
  unbounded above and below, so we can index the distinct zeros in
  increasing order by $k \in \Z$. Let
  \[
    T_{N} = a_{N} - a_{-N} \quad\text{and}\quad
    n = \Bigl\lfloor\frac{T_{N}}{2L_{P}}\Bigr\rfloor.
  \]
  Since $T_{N} \to \infty$, we may take $N$ large enough that $n \geq 1$.
  We use the angles $2\pi a_{k}/T_{N}$ for $-N \leq k < N$. The first
  angle increased by $2\pi$ is $2\pi a_{N}/T_{N}$, so the last gap also
  comes from two consecutive zeros of $P$. Therefore, every angular gap is
  at most $2\pi L_{P}/T_{N} \leq \pi/n$.

  By Lemma~\ref{lem:circlenodes} there are nonnegative numbers $w_{k}$ of
  sum $1$ for which
  \[
    \sum_{k = -N}^{N - 1}w_{k}e^{-2\pi il a_{k}/T_{N}} = 0
    \quad\text{for } 1 \leq l \leq n.
  \]
  Let
  \[
    M_{N}(z) = -\sum_{k = -N}^{N - 1}w_{k}
      \cot\Bigl(\frac{\pi(z - a_{k})}{T_{N}}\Bigr).
  \]
  With $c_{k} = T_{N}w_{k}$ this is the function \eqref{eqn:cotaverage}
  for the period $T_{N}$ and the numbers $a_{-N}, \ldots, a_{N - 1}$, and
  its first $n$ moments vanish. Thus the index $j$ in
  Lemma~\ref{lem:cotangents} is at least $n + 1$, and the lemma gives
  \[
    |M_{N}(z) - i| \leq e^{-2\pi(n + 1)y/T_{N}}|M_{N}(z) + i|
    \quad\text{for } y > 0.
  \]
  Since $(n + 1)/T_{N} > 1/(2L_{P})$, every one of these quotients
  satisfies \eqref{eqn:disk} with the same $\lambda = \pi/(2L_{P})$.

  The poles introduced by repetition need not be zeros of $P$. However, in
  $[a_{-N},a_{N})$ all the poles are simple and are zeros of $P$. These
  intervals increase to $\R$. Thus Lemma~\ref{lem:limit} gives a
  subsequence of the products $PM_{N}$ converging uniformly on compact
  sets to a partner $Q$ with $d(P + iQ) \geq \pi/(2L_{P})$. This proves
  the lemma.
\end{proof}

We can now finish the proof of Theorem~\ref{thm:largest}.

\begin{proof}[Proof of Theorem~\ref{thm:largest}(a)]
  If $d_{\max}(P) > 0$, then some partner of $P$ has positive defect, and
  $L_{P} < \infty$ by Lemma~\ref{lem:phase}. Conversely, if
  $L_{P} < \infty$, then Lemmas~\ref{lem:phase} and~\ref{lem:lowerbound}
  give
  \[
    0 < \frac{\pi}{2L_{P}} \leq d_{\max}(P) \leq \frac{\pi}{L_{P}}.
  \]
  This proves (a). Parts (b) and (c) of the theorem were proved in
  \S\ref{sec:limits}. This completes the proof of
  Theorem~\ref{thm:largest}.
\end{proof}

\subsection{Sharpness of the lower bound}

We now show that the constant $\pi/2$ in the lower bound is best possible.
Two equally spaced zeros in a period of length $\pi$ give a progression of
difference $\pi/2$ and largest defect $2$. In the following example we
move one of the two zeros a little in each period.

\begin{example}[Sharpness of the lower bound] \label{ex:sharp}
  Let $0 < \theta < \pi/2$ and let $P(z) = \cos(z)\cos(z + \theta)$. Its
  distinct zeros are the two progressions $\pi/2 + k\pi$ and
  $\pi/2 - \theta + k\pi$ with $k \in \Z$. The successive gaps have
  lengths $\theta$ and $\pi - \theta$, so $L_{P} = \pi - \theta$. For the
  period $T = \pi$ there are two distinct zeros in each period, and they
  differ by $\theta \neq T/2$. By the discussion following
  Theorem~\ref{thm:periodic}, $d_{\max}(P) = \pi/T = 1$. Hence
  \[
    d_{\max}(P)L_{P} = \pi - \theta \longrightarrow \pi/2
    \qquad\text{as } \theta \uparrow \pi/2.
  \]
  Together with Theorem~\ref{thm:largest}(a), this proves that the infimum
  of $d_{\max}(P)L_{P}$ over zero sets with bounded gaps equals $\pi/2$.
\end{example}

For this example every choice of two nonnegative weights with sum $\pi$
gives a maximizing partner. The two extreme choices give $Q/P = \tan(z)$
and $Q/P = \tan(z + \theta)$. Their average gives
\[
  Q(z) = \frac{P(z)}{2}\bigl(\tan(z) + \tan(z + \theta)\bigr)
  = -\frac{1}{2}P'(z).
\]
We will see in Example~\ref{ex:minmax} what distinguishes this last
choice.

\subsection{The gap condition on the circle} \label{subsec:circle}

We now compare the condition on the gaps in Lemma~\ref{lem:circlenodes}
with earlier results. Mhaskar, Narcowich, and Ward construct quadrature
formulas with nonnegative weights at scattered points on spheres of every
dimension. For the circle they
obtain~\cite[Cor.~4.1 and eq.~(4.6), p.~1128]{MhaskarNarcowichWard2001}
nonnegative weights that integrate every trigonometric polynomial of
degree at most $n$ when the largest angular gap is less than $1/(2n)$.
Their mesh norm is half the largest angular gap. The
corrigendum~\cite[pp.~453--454]{MhaskarNarcowichWard2001} concerns the
bounds on the weights. Lemma~\ref{lem:circlenodes} allows a largest
angular gap of $\pi/n$, including equality. The length $\pi/n$ cannot be
increased for any $n$. For $0 < \epsilon < \pi/2$ the $2n$ solutions of
$\cos(nt) = \sin(\epsilon)$ on the circle have gaps that are alternately
$(\pi - 2\epsilon)/n$ and $(\pi + 2\epsilon)/n$, and for all weights of
sum $1$ at these nodes the weighted mean of $\cos(nt)$ is $\sin(\epsilon)$
instead of $0$.

There is a necessary condition with the same gap bound and a different
degree of exactness. If positive weights at the nodes give the mean of
every trigonometric polynomial of degree at most $2n - 1$, then every
angular gap is at most $\pi/n$. Kunis~\cite[Rem.~3.4(i), p.~7]{Kunis2026}
attributes this bound to Reimer and Yudin and refers to
Reimer~\cite[Thm.~6.21]{Reimer2003}. Kunis takes the circumference to be
$1$ and bounds the covering radius by $1/(4n)$. The covering radius is
half the largest gap.
Peherstorfer~\cite[Thm.~3.1(c), eq.~(33), p.~1691]{Peherstorfer2011}
characterizes the nodes of quadrature formulas with positive weights by
means of polynomials whose zeros lie in the open unit disk.

We can deduce the necessary condition directly from
Theorem~\ref{thm:periodic} and Lemma~\ref{lem:phase}. Repeat the nodes
with period $2\pi$, and let $P$ be the product of the functions
$\sin((z - t)/2)$ over the nodes $t$ in one period. Multiplying the
weights by $2\pi$ gives $\gamma_{0} = 2\pi$ and $\gamma_{j} = 0$ for
$1 \leq j \leq 2n - 1$. Thus $d_{\max}(P) \geq n$ and $L_{P} \leq \pi/n$.
Consequently, gaps of at most $\pi/n$ are sufficient for degree $n$ and
necessary for degree $2n - 1$. This is the analog on the circle of the
factor of $2$ between the two bounds in Theorem~\ref{thm:largest}(a).

\section{Examples} \label{sec:onezero}

In this section we give three examples. The first shows that $d_{\max}(P)$
is not affected by the growth of $P$ or by the multiplicities of its
zeros. The other two concern zero sets that contain one point in each
interval of a partition of the real line, where the largest defect can be
one third of its value for equally spaced zeros.

\subsection{Periodic zeros with unbounded multiplicities}

Theorem~\ref{thm:periodic} makes no assumption on the multiplicities of
the zeros or on the growth of $P$. In the next example the distinct zeros
are periodic, but their multiplicities are not, and $P$ does not have
finite exponential type.

\begin{example}[A product of maximal type] \label{ex:maximaltype}
  Let $R(z) = \prod_{n = 1}^{\infty}\cos(z/(2n + 1))$, and let
  $P_{0}(z) = R(z)\cos(z)$. The product converges uniformly on compact
  sets because $\sum_{n}(2n + 1)^{-2} < \infty$. By Euler's product for
  the cosine~\cite[Ch.~IX, \S158, p.~121]{Euler1748},
  \[
    P_{0}(z) = \prod_{n = 0}^{\infty}\prod_{j = 1}^{\infty}
      \Bigl(1 - \frac{4z^{2}}{(2n + 1)^{2}(2j - 1)^{2}\pi^{2}}\Bigr).
  \]
  The zeros of the factors are the numbers $\pm(2n + 1)(2j - 1)\pi/2$. The
  sum of the squares of their reciprocals is finite, because it equals
  $8/\pi^{2}$ times the square of $\sum_{n \geq 0}(2n + 1)^{-2}$. Hence
  the double product converges absolutely. Since
  $1 - z^{2}/s^{2} = (1 - z/s)e^{z/s}(1 + z/s)e^{-z/s}$, this product is a
  representation \eqref{eqn:LPproduct} of $P_{0}$ with $a = 0$ and
  $\beta = 0$, in which the numbers $x_{k}$ are the zeros of the factors.
  So $P_{0} \in \LP$, and its Gaussian parameter is $0$. Every zero of $R$
  is an odd multiple of $\pi/2$, so the distinct zeros of $P_{0}$ are
  precisely the numbers $\pi/2 + k\pi$ with $k \in \Z$. For odd $q$, the
  multiplicity of the zero $q\pi/2$ is the number of positive divisors of
  $|q|$, so the multiplicities are unbounded.

  Next we consider the growth of $P_{0}$. The inequalities
  $|\cos(w)| \leq \cosh(|w|)$ and $\log(\cosh(t)) \leq \min\{t,t^{2}/2\}$
  for $t \geq 0$ give $\log\bigl(\max_{|z| = r}|R(z)|\bigr) = O(r\log(r))$
  if we use the bound $t$ for the factors with $2n + 1 \leq r$ and the
  bound $t^{2}/2$ for the others. On the other hand, for every $N$ we have
  \[
    \liminf_{y \to \infty}\frac{\log(R(iy))}{y}
    \geq \sum_{n = 1}^{N}\frac{1}{2n + 1},
  \]
  since the omitted factors are at least $1$ on the imaginary axis. Thus
  $P_{0}$ has order $1$ and maximal type.

  For $\beta \geq 0$ let $R_{\beta}(z) = e^{-\beta^{2}z^{2}/2}R(z)$, and
  let
  \[
    P(z) = R_{\beta}(z)\cos(z) \quad\text{and}\quad
    Q(z) = R_{\beta}(z)\sin(z).
  \]
  The functions $P$ and $\cos(z)$ have the same distinct zeros, and
  $\sin(z)$ is a maximizing partner of $\cos(z)$ with defect $1$ by
  Example~\ref{ex:cosine}. By Theorem~\ref{thm:multiplicities}, $Q$ is a
  maximizing partner of $P$, and $d_{\max}(P) = 1$ for every $\beta$. Even
  for $\beta = 0$ the function $P(z) + iQ(z) = R_{\beta}(z)e^{iz}$ does
  not have finite exponential type, so the definition of the defect by
  means of the indicator does not apply to it.
\end{example}

\subsection{One zero in each interval of a partition}

Throughout this subsection we let $L > 0$, and we assume that for every
$k \in \Z$ the interval $[kL, (k + 1)L)$ contains exactly one distinct
zero of $P$, which we denote by $a_{k}$. The zeros of $\sin(\pi z/L)$ have
this property, as do the zeros of the functions in
Examples~\ref{ex:onezero} and~\ref{ex:three}. The bounds of
Theorem~\ref{thm:largest}(a) give the following corollary.

\begin{corollary} \label{cor:onezero}
  We have $L \leq L_{P} \leq 2L$ and
  \[
    \frac{\pi}{4L} \leq d_{\max}(P) \leq \frac{\pi}{L}.
  \]
\end{corollary}

\begin{proof}
  Since $kL \leq a_{k} < (k + 1)L$ for every $k$, each gap
  $a_{k + 1} - a_{k}$ is less than $2L$, and $(a_{n} - a_{0})/n \to L$ as
  $n \to \infty$. The quotient $(a_{n} - a_{0})/n$ is the average of $n$
  consecutive gaps, so it is at most $L_{P}$. Thus $L \leq L_{P} \leq 2L$,
  and the bounds for $d_{\max}(P)$ follow from
  Theorem~\ref{thm:largest}(a). This proves the corollary.
\end{proof}

By Corollary~\ref{cor:progression} the upper bound $\pi/L$ is attained
when the zeros are equally spaced. Example~\ref{ex:onezero} shows that
equal spacing is not necessary. On the other hand, Example~\ref{ex:three}
gives periodic sets for which $d_{\max}(P) = \pi/(3L)$.

\begin{example}[Unequally spaced zeros] \label{ex:onezero}
  Let $L > 0$, and let
  \[
    \omega(z) = (1 + iz)e^{i\pi z/L}.
  \]
  Since $1 + iz = 1 - z/i$ and $\re(1/i) = 0$, this is a representation
  \eqref{eqn:Hproduct} with $\alpha = 0$, $d(\omega) = \pi/L$, and the
  single zero $\alpha_{1} = i$. So $\omega \in \Hclass$. Its real and
  imaginary parts on the real axis are the restrictions of
  \begin{align*}
    P(z) & = \cos\Bigl(\frac{\pi z}{L}\Bigr) - z\sin\Bigl(\frac{\pi z}{L}\Bigr)
             \quad\text{and} \\
    Q(z) & = \sin\Bigl(\frac{\pi z}{L}\Bigr) + z\cos\Bigl(\frac{\pi z}{L}\Bigr).
  \end{align*}
  The function $P$ is not identically zero, so it belongs to $\LP$ by the
  theorem of Levin on the real and imaginary parts of a function in
  $\Hclass$~\cite[Ch.~VIII, Thm.~5, pp.~335--336]{Levin1980}. In
  particular, all its zeros are real. A real number $x$ is a zero of $P$
  if and only if $\sin(\pi x/L) \neq 0$ and $\cot(\pi x/L) = x$. On each
  interval $(kL, (k + 1)L)$ the function $\cot(\pi x/L) - x$ decreases
  from $\infty$ to $-\infty$, and its derivative is negative. Hence $P$
  has exactly one zero $a_{k}$ in each interval $[kL, (k + 1)L)$, and this
  zero is simple.

  Thus $P$ satisfies the assumptions of this subsection, and the function
  $Q$ is admissible for $P$. By Corollary~\ref{cor:onezero} the defect
  $d(\omega) = \pi/L$ is the largest possible, so $d_{\max}(P) = \pi/L$.
  Since $L \leq L_{P} \leq \pi/d_{\max}(P) = L$, we also have $L_{P} = L$.
  Thus the upper bound in Theorem~\ref{thm:largest}(a) is attained. The
  zeros are not equally spaced. As $k \to \infty$ the zero $a_{k}$
  approaches the left endpoint $kL$ of its interval, and as
  $k \to -\infty$ it approaches the right endpoint $(k + 1)L$.
\end{example}

If the zeros of $P$ also have period $NL$ for a positive integer $N$, then
the distinct zeros of $P$ in $[0, NL)$ are the numbers
$a_{0}, \ldots, a_{N - 1}$, and Theorem~\ref{thm:periodic} applies. In the
following example $N = 3$.

\begin{example}[Three zeros in a period] \label{ex:three}
  Let $L > 0$ and $1 \leq a < 2$, and let
  \[
    P(z) = \sin\Bigl(\frac{\pi z}{3L}\Bigr)
      \sin\Bigl(\frac{\pi(z - aL)}{3L}\Bigr)
      \sin\Bigl(\frac{\pi(z - 2L)}{3L}\Bigr).
  \]
  The zeros of $P$ have period $3L$. The zeros in $[0, 3L)$ are
  $a_{0} = 0$, $a_{1} = aL$, and $a_{2} = 2L$, and each interval
  $[kL, (k + 1)L)$ contains exactly one zero. The lengths of the intervals
  between consecutive zeros are $aL$, $(2 - a)L$, and $L$, so
  $L_{P} = aL$.

  We apply Theorem~\ref{thm:periodic} with $N = 3$. The points
  $e^{-2\pi i a_{k}/(3L)}$ are $1$, $e^{-2\pi ia/3}$, and $e^{-4\pi i/3}$.
  The origin lies outside the convex hull of finitely many points of the
  unit circle if and only if these points lie in an open half-plane
  bounded by a line through the origin, that is, if and only if the angle
  between some two consecutive points is greater than $\pi$. Here the
  largest angle between consecutive points is $2\pi a/3$. So the origin
  belongs to the convex hull if and only if $a \leq 3/2$, and $m \geq 1$
  if and only if $a \leq 3/2$.

  If $a = 1$, then $P(z) = \sin(\pi z/L)/4$, and $d_{\max}(P) = \pi/L$. If
  $1 < a \leq 3/2$, then $m \geq 1$. By Theorem~\ref{thm:periodic} and
  Theorem~\ref{thm:largest}(a),
  \[
    \frac{\pi(m + 1)}{3L} = d_{\max}(P) \leq \frac{\pi}{aL} < \frac{\pi}{L}.
  \]
  Thus $m + 1 < 3$, so $m = 1$ and
  \[
    d_{\max}(P) = \frac{2\pi}{3L} \quad\text{for } 1 < a \leq 3/2.
  \]
  The numbers $c_{0}$, $c_{1}$, and $c_{2}$ of Theorem~\ref{thm:periodic}
  are proportional to $\sin(2\pi(2 - a)/3)$, $\sin(2\pi/3)$, and
  $\sin(2\pi a/3)$, with sum $3L$. We see this by taking the imaginary
  parts of the equations $\gamma_{1} = 0$ and
  $e^{4\pi i/3}\gamma_{1} = 0$. If $3/2 < a < 2$, then $m = 0$ and
  \[
    d_{\max}(P) = \frac{\pi}{3L} \quad\text{for } 3/2 < a < 2.
  \]
  In this case every choice of nonnegative numbers $c_{0}$, $c_{1}$, and
  $c_{2}$ with sum $3L$ gives the defect $d_{\max}(P)$.

  The product $d_{\max}(P)L_{P}$ equals $2\pi a/3$ for $1 < a \leq 3/2$
  and $\pi a/3$ for $3/2 < a < 2$. At $a = 3/2$ we have $c_{2} = 0$, the
  other zeros form an arithmetic progression with difference $3L/2$, and
  the product has its largest possible value $\pi$. As $a$ decreases to
  $3/2$ from above, the product approaches the lower bound $\pi/2$. Thus a
  small change in the zeros can change $d_{\max}(P)$ by a factor of $2$.
\end{example}

\section{The strip bound for the differential operator}
\label{sec:operator}

In this section we return to the operator $P(D)$ defined in
\S\ref{sec:intro}. We prove Corollary~\ref{cor:operator} and show that its
bound is best possible in general, although it can be improved for some
operators. Then we give a function of order $1$ and mean type for which
$d_{\max}(P) = 0$.

\subsection{\texorpdfstring{Proof of Corollary~\ref{cor:operator}}{Proof
of the corollary on differential operators}}

We will need the following theorem of Bleecker and
Csordas~\cite[Thm.~3.2, p.~191]{BleeckerCsordas2001} on the operator
$e^{-tD^{2}}$. Br\"and\'en and
Chasse~\cite[Thm.~1.7, p.~182]{BrandenChasse2017} restate this theorem.

\begin{proposition}[Bleecker and Csordas] \label{prop:gaussianop}
  Let $t > 0$ and $r \geq 0$, and let $f$ be a nonconstant real polynomial
  whose zeros lie in the strip $S(r)$. Then the zeros of the polynomial
  $e^{-tD^{2}}f$ lie in the strip $S(\sqrt{\max\{r^{2} - 2t, 0\}})$.
\end{proposition}

\begin{proof}[Proof of Corollary~\ref{cor:operator}]
  Write $P(z) = e^{-\beta^{2}z^{2}/2}P_{0}(z)$ as in
  \S\ref{subsec:functionP}. We first apply $e^{-\beta^{2}D^{2}/2}$ and
  then $P_{0}(D)$. Multiplying the power series for the two factors gives
  the Taylor series for $P$. Since the sums that define the operators on
  polynomials are finite, it follows that
  \[
    P(D)f = P_{0}(D)\bigl(e^{-\beta^{2}D^{2}/2}f\bigr)
  \]
  for every polynomial $f$. Let $r \geq 0$, and let $f$ be a real
  polynomial whose zeros lie in the strip $S(r)$. If $f$ is identically
  zero, then so is $P(D)f$. Now suppose that $f$ is not identically zero.

  The polynomial $e^{-\beta^{2}D^{2}/2}f$ is real and has the same leading
  coefficient as $f$, since all the terms after $f$ involve derivatives of
  positive order. If $\beta > 0$ and $f$ is not constant, then the zeros
  of $e^{-\beta^{2}D^{2}/2}f$ lie in the strip
  $S(\sqrt{\max\{r^{2} - \beta^{2}, 0\}})$ by
  Proposition~\ref{prop:gaussianop} with $t = \beta^{2}/2$. If $\beta = 0$
  or $f$ is constant, then the same conclusion holds because
  $e^{-\beta^{2}D^{2}/2}f = f$.

  By Theorem~\ref{thm:multiplicities}, applied with $P_{1} = P_{0}$ and
  $R(z) = e^{-\beta^{2}z^{2}/2}$, we have $d_{\max}(P_{0}) = d_{\max}(P)$.
  Also $d_{\max}(P) > 0$ by Theorem~\ref{thm:largest}(a). By
  Theorem~\ref{thm:largest}(c), applied to $P_{0}$, the function $P_{0}$
  has a representation \eqref{eqn:bcrep} with $\lambda = d_{\max}(P)$. So
  Proposition~\ref{prop:bc}, applied to $e^{-\beta^{2}D^{2}/2}f$, shows
  that $P(D)f$ is a real polynomial that is identically zero or has all
  its zeros in the strip of the corollary, because
  \[
    \max\bigl\{\max\{r^{2} - \beta^{2}, 0\} - d_{\max}(P)^{2}, 0\bigr\}
    = \max\{r^{2} - \beta^{2} - d_{\max}(P)^{2}, 0\}.
  \]
  This proves the corollary.
\end{proof}

\subsection{How good is the bound?}

The strip in Corollary~\ref{cor:operator} is the best possible in terms of
$r$, $\beta$, and $d_{\max}(P)$. To see this, let $a > 0$ and
$P(z) = e^{-\beta^{2}z^{2}/2}\cos(az)$. The zeros of $P$ form an
arithmetic progression with difference $\pi/a$, and $L_{P} = \pi/a$. So
$d_{\max}(P) = a$ by Corollary~\ref{cor:progression} and
Theorem~\ref{thm:largest}(a). For $f(z) = z^{2} + r^{2}$ we have
$P(D)f = f - (\beta^{2} + a^{2})f''/2$, and so
\[
  P(D)f(z) = z^{2} + r^{2} - \beta^{2} - a^{2}.
\]
If $r^{2} \geq \beta^{2} + a^{2}$, then the zeros of this polynomial are
the points $\pm i\sqrt{r^{2} - \beta^{2} - a^{2}}$, which lie on the
boundary of the strip of the corollary. If $r^{2} < \beta^{2} + a^{2}$,
then the strip of the corollary is the real axis, and no smaller strip is
possible.

On the other hand, a factorization of $P$ can give a smaller strip for a
particular operator. Consider the function
$P(z) = \cos(z)\cos(z + \theta)$ of Example~\ref{ex:sharp}. Here
$\beta = 0$ and $d_{\max}(P) = 1$, so Corollary~\ref{cor:operator} gives
$S(1)$ for real polynomials whose zeros lie in $S(\sqrt{2})$. Each cosine
factor has a representation \eqref{eqn:bcrep} with $\lambda = 1$, where
$h = 1/2$ for the first factor and $h = e^{i\theta}/2$ for the second.
Proposition~\ref{prop:bc} applied successively to the two factors gives
$S(1)$ after the first application and $S(0)$ after the second. Thus in
this example every resulting polynomial that is not identically zero has
only real zeros.

\subsection{Order, type, and gaps}

We now return to the growth assumptions in the question of Br\"and\'en and
Chasse. Example~\ref{ex:maximaltype} gives a function of maximal type for
which we can find a partner of positive defect. The following example goes
in the other direction. The distinction between counting zeros with and
without multiplicity is important here.

\begin{example}[Unbounded gaps at order one] \label{ex:longgaps}
  Let
  \[
    P(z) = \prod_{k = 1}^{\infty}
      \Bigl(1 - \frac{z^{2}}{k^{4}}\Bigr)^{k}.
  \]
  The zeros at $\pm k^{2}$ have multiplicity $k$. In \eqref{eqn:LPproduct}
  the exponential factors belonging to $k^{2}$ and $-k^{2}$ cancel, and
  $\sum_{k \geq 1}2k/k^{4} < \infty$. Thus $P \in \LP$. The gap between
  $k^{2}$ and $(k + 1)^{2}$ has length $2k + 1$, so $d_{\max}(P) = 0$ by
  Theorem~\ref{thm:largest}(a). By part (c) of the same theorem, no
  representation \eqref{eqn:bcrep} with $\lambda > 0$ is possible.

  To verify the growth condition, note that on $|z| = R^{2}$ each factor
  has its maximum modulus at $z = iR^{2}$. Hence
  \[
    \log\bigl(\max_{|z| = R^{2}}|P(z)|\bigr)
    = \sum_{k \geq 1}k\log\Bigl(1 + \frac{R^{4}}{k^{4}}\Bigr).
  \]
  For $k \leq R$ the logarithm is at least $\log(2)$ and at most
  $\log(2) + 4\log(R/k) \leq \log(2) + 4R/k$. Thus the sum over these $k$
  lies between positive constant multiples of $R^{2}$ for $R \geq 2$. The
  sum over $k > R$ is at most $R^{4}\sum_{k > R}k^{-3} = O(R^{2})$. This
  proves that $P$ has order $1$ and mean type.
\end{example}

For this particular $P$ we can also show directly that for a given $r > 0$
no single $\rho < r$ works for all the real polynomials whose zeros lie in
$S(r)$.

\begin{proposition} \label{prop:nonarrowing}
  Let $P$ be the function of Example~\ref{ex:longgaps}, let $r > 0$, and
  let $0 \leq \rho < r$. Then there is a real polynomial $f$ whose zeros
  lie in the strip $S(r)$ such that $P(D)f$ has a zero outside the strip
  $S(\rho)$.
\end{proposition}

\begin{proof}
  The quadratic polynomial $z^{2} + r^{2}$ has its zeros on the boundary
  of $S(r)$. By multiplying it by polynomials with only real zeros we can
  test the behavior of $P$ at points in the long gaps between the zeros of
  $P$.

  For real $t$ let $u_{n}(z) = (1 + tz/n)^{n}$. If $B$ is any entire
  function, then
  \[
    B(D)u_{n}(z) \longrightarrow B(t)e^{tz}
  \]
  uniformly on compact sets. In fact, $u_{n}^{(j)}(z)$ tends to
  $t^{j}e^{tz}$ for each $j$, and on $|z| \leq R$ its absolute value is at
  most $|t|^{j}e^{|t|R}$. Thus we may pass to the limit term by term in
  the Taylor series defining $B(D)u_{n}$. By the product rule,
  \begin{align*}
    P(D)\bigl[(z^{2} + r^{2})u_{n}\bigr]
    & = (z^{2} + r^{2})P(D)u_{n} + 2zP'(D)u_{n} + P''(D)u_{n} \\
    & \longrightarrow e^{tz}\bigl[(z^{2} + r^{2})P(t) + 2zP'(t) + P''(t)\bigr].
  \end{align*}
  For $P(t) \neq 0$ the limit can be written as
  \[
    e^{tz}P(t)\Bigl[\Bigl(z + \frac{P'(t)}{P(t)}\Bigr)^{2}
    + r^{2} - A(t)\Bigr],
  \]
  where logarithmic differentiation of the product gives
  \[
    A(t) = -\Bigl(\frac{P'}{P}\Bigr)'(t)
    = \sum_{k \geq 1}k
      \Bigl(\frac{1}{(t - k^{2})^{2}} + \frac{1}{(t + k^{2})^{2}}\Bigr).
  \]
  Let $t = s^{2}$ with $s = m + 1/2$ for a positive integer $m$. Since $t$
  is not an integer, $P(t) \neq 0$. Since $(s + k)^{2} \geq 4sk$, we have
  \[
    A(s^{2})
    = \sum_{k \geq 1}k
      \Bigl(\frac{1}{(s^{2} - k^{2})^{2}} + \frac{1}{(s^{2} + k^{2})^{2}}\Bigr)
    \leq 2\sum_{k \geq 1}\frac{k}{(s + k)^{2}(s - k)^{2}}
    \leq \frac{1}{2s}\sum_{j \in \Z}\frac{1}{(j + 1/2)^{2}}.
  \]
  The last sum does not depend on $m$, so $A(s^{2}) \to 0$ as
  $m \to \infty$. Choose $m$ so large that $A(t) < r^{2} - \rho^{2}$. Then
  the limit is not identically zero and has two zeros outside $S(\rho)$.
  By Hurwitz's theorem~\cite[Thm.~2, p.~178]{Ahlfors1979}, the polynomial
  $P(D)[(z^{2} + r^{2})u_{n}]$ has a zero outside $S(\rho)$ for all
  sufficiently large $n$. The zeros of $(z^{2} + r^{2})u_{n}$ are $\pm ir$
  and $-n/t$, and they lie in $S(r)$. This proves the proposition.
\end{proof}

\part{Quadrature and sampling}

\section{Defect and exact quadrature} \label{sec:criterion}

So far we have constructed maximizing partners without describing all the
systems of weights that give the largest defect. For periodic zeros the
finite moment equations give a choice of periodic weights, but they do not
describe the weights of an arbitrary maximizing partner. Even when the
zero set is periodic, the averaging argument in \S\ref{sec:periodic} need
not recover the partner with which we started. In this section we find a
condition on the individual weights, with no assumption of periodicity.

For a trigonometric polynomial on a circle, vanishing moments say that the
weighted sum of its values agrees with its mean. On the real line we will
replace the finite set of frequencies by an interval. The reason for this
choice is the exponential rate at which the quotient approaches $i$.

Let $Q$ be a partner of $P$ with $d(P + iQ) \geq \lambda > 0$, and let
$M = Q/P$. By Lemma~\ref{lem:disk} the quotient $M$ approaches $i$ in the
upper half-plane at exponential rate at least $2\lambda$. Let $F$ be an
entire function that is small at infinity on every horizontal line. By
Cauchy's theorem, the integral of $F(z)(M(z) - i)$ over a horizontal line
in the upper half-plane does not change when we raise the line. If $F$
grows more slowly than $e^{2\lambda y}$ as the line rises, then the
integral tends to $0$, and so it is $0$ on every line. On the other hand,
when the line approaches the real axis, the imaginary part of $M$
approaches the measure that has mass $c_{k}$ at each zero $a_{k}$. In this
way a sum of values of $F$ at the zeros of $P$ is related to the integral
of $F$ over $\R$. The two conditions on $F$ that we used suggest the
following class of functions.

For $\tau > 0$ let $\E_{\tau}$ denote the set of all entire functions $F$
for which there are numbers $a$ and $C$ with $0 \leq a < \tau$ such that
\begin{equation} \label{eqn:decay}
  (1 + |z|^{2})|F(z)| \leq Ce^{a|y|} \quad\text{for } z \in \C.
\end{equation}
For example, for $\epsilon > 0$ let
\begin{equation} \label{eqn:sincsquare}
  F_{\epsilon}(z) = \Bigl(\frac{\sin(\epsilon z)}{\epsilon z}\Bigr)^{2},
\end{equation}
with $F_{\epsilon}(0) = 1$. The formula
\begin{equation} \label{eqn:sincformula}
  \frac{\sin(w)}{w} = \frac{1}{2}\int_{-1}^{1}e^{i\xi w}\,d\xi
\end{equation}
shows that $|\sin(w)/w| \leq e^{|\im w|}$. Since
$|\sin(w)| \leq e^{|\im w|}$ also, the function $F_{\epsilon}$ satisfies
\eqref{eqn:decay} with $a = 2\epsilon$. Thus $F_{\epsilon}$ belongs to
$\E_{\tau}$ when $2\epsilon < \tau$. If $F$ belongs to $\E_{\tau}$, then
so does every translate $z \mapsto F(z - u)$ with $u$ real, because
$1 + |z|^{2} \leq 2(1 + u^{2})(1 + |z - u|^{2})$.

We say that weights $c_{k}$ are \textit{exact on} $\E_{\tau}$ if
\begin{equation} \label{eqn:exact}
  \sum_{k}c_{k}F(a_{k}) = \int_{\R}F(t)\,dt
\end{equation}
for every $F \in \E_{\tau}$. In this case we call $\tau$ a
\textit{bandwidth} of the quadrature formula \eqref{eqn:exact}. The
integral and the series converge absolutely, because $(1 + t^{2})|F(t)|$
is bounded on $\R$ and $\sum_{k}c_{k}/(1 + a_{k}^{2}) < \infty$.

The following theorem describes the partners whose defect is at least
$\lambda$.

\begin{theorem} \label{thm:criterion}
  Let $P \in \LP$, with zeros of arbitrary multiplicities. Let $Q$ be
  admissible for $P$, and let $M = Q/P$ be given by \eqref{eqn:M}. For
  $\lambda > 0$, we have $d(P + iQ) \geq \lambda$ if and only if the
  following three conditions hold.
  \begin{enumerate}
    \item[\textup{(a)}] We have $p = 0$.
    \item[\textup{(b)}] The weights $c_{k}$ are exact on $\E_{2\lambda}$.
    \item[\textup{(c)}] We have $\lim_{y \to \infty}\re M(iy) = 0$.
  \end{enumerate}
\end{theorem}

For example, the partner $Q(z) = \sin(z)$ of $P(z) = \cos(z)$ has defect
$1$ and weights $c_{k} = \pi$ (Example~\ref{ex:cosine}). By the theorem
these weights are exact on $\E_{2}$, that is,
\[
  \pi\sum_{k \in \Z}F\Bigl(\frac{\pi}{2} + k\pi\Bigr) = \int_{\R}F(t)\,dt
  \quad\text{for every } F \in \E_{2}.
\]
This is a form of the Poisson summation formula.

Suppose that the weights $c_{k}$ are exact on some $\E_{\tau}$ with
$\tau > 0$. Lemma~\ref{lem:exactM} will show that there is exactly one
partner $Q$ that has these weights and satisfies (a) and (c). By the
theorem, $2d(P + iQ)$ is then the largest number $\tau$ for which these
weights are exact on $\E_{\tau}$.

\subsection{Necessity of the three conditions}

We first prove that the conditions in Theorem~\ref{thm:criterion} are
necessary.

\begin{proof}[Proof of necessity in Theorem~\ref{thm:criterion}]
  Suppose that $d(P + iQ) \geq \lambda$. Then (a) holds by
  Corollary~\ref{cor:first}(b), and \eqref{eqn:Mminusi} gives (c). To
  prove (b), let $F \in \E_{2\lambda}$ satisfy \eqref{eqn:decay} with
  $a < 2\lambda$, and let $y > 0$. The function $F(w)(M(w + iy) - i)$ of
  $w$ is analytic for $\im w > -y$. By \eqref{eqn:decay},
  \eqref{eqn:Mminusi}, and Cauchy's theorem, its integral over $\R$ is
  equal to its integral over the line $\im w = v$ for every $v > 0$.
  Therefore,
  \[
    \Bigl|\int_{\R}F(x)\bigl(M(x + iy) - i\bigr)\,dx\Bigr|
    \leq \frac{2}{e^{2\lambda(y + v)} - 1}
      \int_{\R}\frac{Ce^{av}}{1 + x^{2}}\,dx
    = \frac{2\pi Ce^{av}}{e^{2\lambda(y + v)} - 1}.
  \]
  The right side tends to $0$ as $v \to \infty$, because $a < 2\lambda$.
  Hence the integral on the left side is $0$. The function $F^{*}$ also
  satisfies \eqref{eqn:decay}, so the same is true with $F^{*}$ in place
  of $F$. Since $F^{*}(x)$ is the complex conjugate of $F(x)$ for real
  $x$, taking complex conjugates gives
  \[
    \int_{\R}F(x)\bigl(M(x + iy) - i\bigr)\,dx = 0
    \quad\text{and}\quad
    \int_{\R}F(x)\bigl(\overline{M(x + iy)} + i\bigr)\,dx = 0.
  \]
  Subtracting these equations and dividing by $2i$, we obtain
  \[
    \int_{\R}F(x)\im M(x + iy)\,dx = \int_{\R}F(x)\,dx
    \quad\text{for } y > 0.
  \]
  Since $p = 0$, formula \eqref{eqn:imM} says that this is
  \begin{equation} \label{eqn:poissonsum}
    \sum_{k}c_{k}\int_{\R}F(x)
      \frac{y}{\pi\bigl((x - a_{k})^{2} + y^{2}\bigr)}\,dx
    = \int_{\R}F(x)\,dx.
  \end{equation}
  Now we let $y \to 0$. The integral of a bounded continuous function
  against the Poisson kernel converges to the value of the function, so
  the $k$th integral in \eqref{eqn:poissonsum} tends to $F(a_{k})$. For
  $0 < y \leq 1$ its absolute value is at most
  \[
    \int_{\R}\frac{C}{1 + x^{2}}\,
      \frac{y}{\pi\bigl((x - a_{k})^{2} + y^{2}\bigr)}\,dx
    = \frac{C(1 + y)}{a_{k}^{2} + (1 + y)^{2}}
    \leq \frac{2C}{1 + a_{k}^{2}},
  \]
  where the equality is the formula for the convolution of two Poisson
  kernels. Since $\sum_{k}c_{k}/(1 + a_{k}^{2}) < \infty$, this estimate
  justifies the interchange of the sum and the integral in
  \eqref{eqn:poissonsum} for $0 < y \leq 1$, and it allows us to pass to
  the limit term by term. We obtain \eqref{eqn:exact}. This proves the
  necessity of (a), (b), and (c).
\end{proof}

\subsection{Construction from exact weights} \label{subsec:construction}

Next we construct a partner from given weights that are exact on
$\E_{2\lambda}$. We start with the partial fraction expansion whose linear
and constant terms are $0$. The only remaining choice will be the real
constant that makes its value at $iy$ tend to $i$.

\begin{lemma} \label{lem:exactM}
  Let $\lambda > 0$, let $c_{k}$ be weights that are exact on
  $\E_{2\lambda}$, and let
  \[
    M_{0}(z) = \frac{1}{\pi}\sum_{k}c_{k}
      \Bigl(\frac{1}{a_{k} - z} - \frac{a_{k}}{1 + a_{k}^{2}}\Bigr).
  \]
  Then the limit $q_{0} = \lim_{y \to \infty}\re M_{0}(iy)$ exists.
  Furthermore, the function
  \[
    Q(z) = P(z)(M_{0}(z) - q_{0})
  \]
  is admissible for $P$ and satisfies $d(P + iQ) \geq \lambda$.
\end{lemma}

\begin{proof}
  We first estimate $\im M_{0}(x + iy)$ uniformly in $x$ for $y > 0$. This
  will allow us to estimate $M_{0}'(iy)$ for $y \geq 2$ by considering the
  values of $\im M_{0}$ on $|z - iy| = 1$. Let $z = x + iy$ with $y > 0$.
  By \eqref{eqn:imM},
  \[
    \im M_{0}(z) = \frac{y}{\pi}\sum_{k}\frac{c_{k}}{|a_{k} - z|^{2}}.
  \]
  To use the exactness of the weights, we multiply $|t - z|^{-2}$ by a
  function of $t$ that removes the poles and is nearly constant on $\R$.
  Let $0 < \sigma < \lambda$, and let
  \[
    F(w) = \frac{\sin(\sigma(w - z))}{w - z}\,
      \frac{\sin(\sigma(w - \bar{z}))}{w - \bar{z}}
    \quad\text{for } w \in \C.
  \]
  By the two estimates that we used for \eqref{eqn:sincsquare}, the entire
  function $F$ satisfies \eqref{eqn:decay} with $a = 2\sigma$. Thus
  $F \in \E_{2\lambda}$. For real $t$ we have
  \[
    F(t) = \frac{|\sin(\sigma(t - z))|^{2}}{|t - z|^{2}}
    = \frac{\sin^{2}(\sigma(t - x)) + \sinh^{2}(\sigma y)}{|t - z|^{2}}.
  \]
  The numerator lies between $\sinh^{2}(\sigma y)$ and
  $\cosh^{2}(\sigma y)$, and $\int_{\R}|t - z|^{-2}\,dt = \pi/y$. Since
  the weights are nonnegative, $\sum_{k}c_{k}F(a_{k})$ lies between
  \[
    \frac{\pi}{y}\sinh^{2}(\sigma y)\im M_{0}(z) \quad\text{and}\quad
    \frac{\pi}{y}\cosh^{2}(\sigma y)\im M_{0}(z),
  \]
  and $\int_{\R}F(t)\,dt$ lies between $\pi\sinh^{2}(\sigma y)/y$ and
  $\pi\cosh^{2}(\sigma y)/y$. The sum and the integral are equal. Hence
  \[
    \tanh^{2}(\sigma y) \leq \im M_{0}(z) \leq \coth^{2}(\sigma y).
  \]
  Letting $\sigma \to \lambda$, we obtain the same inequalities with
  $\lambda$ in place of $\sigma$. In particular,
  \begin{equation} \label{eqn:poissonestimate}
    |\im M_{0}(x + iy) - 1| \leq \frac{1}{\sinh^{2}(\lambda y)}
    \quad\text{for } x \in \R \text{ and } y > 0.
  \end{equation}

  Next we estimate $M_{0}'(iy)$. Let $y \geq 2$. Since $M_{0}$ is analytic
  in the disk $|z - iy| < y$, which lies in the open upper half-plane, the
  Taylor series of $M_{0}$ about $iy$ converges uniformly on the circle
  $|z - iy| = 1$. In the expansion of $\im M_{0}(iy + e^{it})$ the
  coefficient of $e^{it}$ is $M_{0}'(iy)/(2i)$, since the conjugate of the
  Taylor series contains only nonpositive powers of $e^{it}$. Therefore,
  \[
    M_{0}'(iy) = \frac{i}{\pi}\int_{0}^{2\pi}
      \bigl(\im M_{0}(iy + e^{it}) - 1\bigr)e^{-it}\,dt.
  \]
  On this circle $\im z \geq y - 1$, so \eqref{eqn:poissonestimate} gives
  \[
    |M_{0}'(iy)| \leq \frac{2}{\sinh^{2}(\lambda(y - 1))}
      = O(e^{-2\lambda y}) \quad\text{as } y \to \infty.
  \]
  Since $dM_{0}(iy)/dy = iM_{0}'(iy)$, the integral of this derivative
  from $2$ to $\infty$ converges absolutely. Thus $M_{0}(iy)$ has a limit,
  which by \eqref{eqn:poissonestimate} is $q_{0} + i$ for some real number
  $q_{0}$. Integrating from $y$ to $\infty$ gives
  \[
    |M_{0}(iy) - q_{0} - i|
    \leq \int_{y}^{\infty}|M_{0}'(iv)|\,dv = O(e^{-2\lambda y})
    \quad\text{as } y \to \infty.
  \]

  Finally, we prove the last statement. The function $M_{0} - q_{0}$ has
  the form \eqref{eqn:M} with $p = 0$ and $q = -q_{0}$, so $Q$ is
  admissible by Proposition~\ref{prop:admissible}. The estimate just
  proved shows that the limit superior of
  $y^{-1}\log|M_{0}(iy) - q_{0} - i|$ is at most $-2\lambda$, and
  \eqref{eqn:defectM} gives $d(P + iQ) \geq \lambda$. This proves the
  lemma.
\end{proof}

For the function $F$ in the proof, the functions
\[
  \frac{yF(t)}{\pi\cosh^{2}(\sigma y)}
  \qquad\text{and}\qquad
  \frac{yF(t)}{\pi\sinh^{2}(\sigma y)}
\]
are the minorant and the majorant of the Poisson kernel
$y/(\pi|t - z|^{2})$ of exponential type $2\sigma$ for which the integral
of the difference is smallest. This follows from a lemma of Carneiro,
Chirre, and Milinovich~\cite[Lem.~9, p.~615]{CarneiroChirreMilinovich2019}
by translation by $x$ and division by $\pi$. So the choice of $F$ is a
natural one.

We can now complete the proof of Theorem~\ref{thm:criterion}.

\begin{proof}[Proof of sufficiency in Theorem~\ref{thm:criterion}]
  Suppose that (a), (b), and (c) hold. By (a) we have $M = q + M_{0}$,
  where $M_{0}$ is the function of Lemma~\ref{lem:exactM} for the weights
  of $Q$. By (b) these weights are exact on $\E_{2\lambda}$, so the lemma
  applies, and $\re M(iy) \to q + q_{0}$ as $y \to \infty$. Thus (c) gives
  $q = -q_{0}$. This means that $Q$ is the function of the lemma, and so
  $d(P + iQ) \geq \lambda$. This completes the proof of
  Theorem~\ref{thm:criterion}.
\end{proof}

\subsection{The maximizing partners}

Theorem~\ref{thm:largest}(b) gives a function $Q$ that attains the largest
defect. When $d_{\max}(P) > 0$, the next corollary shows that every such
function is obtained from weights that are exact on $\E_{2d_{\max}(P)}$.

\begin{corollary} \label{cor:maximizers}
  Suppose that $d_{\max}(P) > 0$. Then $2d_{\max}(P)$ is the largest
  number $\tau$ for which there are weights that are exact on $\E_{\tau}$.
  If $c_{k}$ are weights that are exact on $\E_{2d_{\max}(P)}$, then the
  limit
  \[
    q_{0} = \lim_{y \to \infty}\frac{1}{\pi}\sum_{k}c_{k}
      \Bigl(\frac{a_{k}}{a_{k}^{2} + y^{2}}
      - \frac{a_{k}}{1 + a_{k}^{2}}\Bigr)
  \]
  exists, and the function
  \[
    Q(z) = P(z)\biggl[\frac{1}{\pi}\sum_{k}c_{k}
      \Bigl(\frac{1}{a_{k} - z}
      - \frac{a_{k}}{1 + a_{k}^{2}}\Bigr) - q_{0}\biggr]
  \]
  is admissible for $P$ and satisfies $d(P + iQ) = d_{\max}(P)$. Every
  admissible function $Q$ for which $d(P + iQ) = d_{\max}(P)$ is obtained
  in this way from its weights.
\end{corollary}

\begin{proof}
  If some weights are exact on $\E_{\tau}$, then Lemma~\ref{lem:exactM}
  with $\lambda = \tau/2$ gives $\tau/2 \leq d_{\max}(P)$. Conversely, by
  Theorem~\ref{thm:largest}(b) there is an admissible function for which
  the defect is $d_{\max}(P)$, and its weights are exact on
  $\E_{2d_{\max}(P)}$ by Theorem~\ref{thm:criterion}. This proves the
  first statement.

  Now let $c_{k}$ be weights that are exact on $\E_{2d_{\max}(P)}$, and
  let $M_{0}$ be as in Lemma~\ref{lem:exactM}. The real part of
  $1/(a_{k} - iy)$ is $a_{k}/(a_{k}^{2} + y^{2})$. So the limit $q_{0}$ in
  the corollary is the limit of $\re M_{0}(iy)$, and the function $Q$ in
  the corollary is $P(M_{0} - q_{0})$. By Lemma~\ref{lem:exactM} the limit
  exists, $Q$ is admissible, and $d(P + iQ) \geq d_{\max}(P)$. Thus
  $d(P + iQ) = d_{\max}(P)$.

  Finally, let $Q$ be any admissible function for which the defect of
  $P + iQ$ is $d_{\max}(P)$, and let $c_{k}$ be its weights. By
  Theorem~\ref{thm:criterion}, these weights are exact on
  $\E_{2d_{\max}(P)}$, and $M = Q/P$ has the form $q + M_{0}$ with
  $\re M(iy) \to 0$ as $y \to \infty$. Thus $q = -q_{0}$, and $Q$ is the
  function of the corollary for the weights $c_{k}$. This proves the
  corollary.
\end{proof}

The gap bounds of Theorem~\ref{thm:largest} can now be stated in terms of
quadrature formulas. Let $\tau_{\max}$ denote the largest bandwidth for
exact quadrature at the prescribed nodes. When $L_{P} < \infty$ we have
\[
  \frac{\pi}{L_{P}} \leq \tau_{\max} = 2d_{\max}(P)
  \leq \frac{2\pi}{L_{P}},
\]
and these bounds are sharp. A single arithmetic progression gives equality
on the right. The two progressions in Example~\ref{ex:sharp} show that the
constant on the left cannot be increased. If $L_{P} = \infty$, then
$d_{\max}(P) = 0$, and by Lemma~\ref{lem:exactM} no weights are exact on
$\E_{\tau}$ for any $\tau > 0$. Thus exact quadrature with nonnegative
weights at the zeros of $P$ is possible for some bandwidth if and only if
the zeros have bounded gaps.

A system of weights that is exact at the largest bandwidth determines the
maximizing partner. However, there can be many such systems of weights, as
we saw in Example~\ref{ex:sharp}.

\subsection{An upper bound from the positions of the zeros}

We can also use Theorem~\ref{thm:criterion} to bound the defect from above
without determining the weights. For this we need the following fact about
the functions in $\E_{\tau}$. Suppose that $F$ satisfies \eqref{eqn:decay}
and that $s$ is a real number with $|s| > a$. Then
\begin{equation} \label{eqn:frequency}
  \int_{\R}F(t)e^{ist}\,dt = 0.
\end{equation}
To prove this for $s > a$, let $v > 0$. By \eqref{eqn:decay} and Cauchy's
theorem, the integral of $F(w)e^{isw}$ over $\R$ is equal to its integral
over the line $\im w = v$. Therefore,
\[
  \Bigl|\int_{\R}F(t)e^{ist}\,dt\Bigr|
  \leq \int_{\R}|F(u + iv)|e^{-sv}\,du
  \leq Ce^{(a - s)v}\int_{\R}\frac{du}{1 + u^{2}} = \pi Ce^{(a - s)v}.
\]
The right side tends to $0$ as $v \to \infty$. For $s < -a$ we use the
lines $\im w = -v$ in the same way.

The following corollary uses only the positions of the zeros. In its proof
we compare the integrals of two functions whose values at the zeros are
nonnegative.

\begin{corollary} \label{cor:cosinetest}
  Suppose that there are a number $\xi_{0} > 0$ and a real number $\eta$
  such that $\cos(\xi_{0}a_{k} + \eta) > 0$ for every zero $a_{k}$ of $P$.
  Then no weights are exact on $\E_{\tau}$ for any $\tau > \xi_{0}$.
  Consequently, $d(P + iQ) \leq \xi_{0}/2$ for every $Q$ admissible for
  $P$.
\end{corollary}

\begin{proof}
  Let $\tau > 0$, and let $c_{k}$ be weights that are exact on
  $\E_{\tau}$. We will show that $\tau \leq \xi_{0}$ by comparing the
  integrals of two functions. Choose $\epsilon > 0$ with
  $2\epsilon < \xi_{0}$ and $2\epsilon < \tau$, and let $F_{\epsilon}$ be
  the function \eqref{eqn:sincsquare}, which is nonnegative on $\R$ and
  belongs to $\E_{\tau}$. Since the weights are exact on $\E_{\tau}$,
  applying Plancherel's theorem to \eqref{eqn:sincformula} gives
  \[
    \sum_{k}c_{k}F_{\epsilon}(a_{k}) = \int_{\R}F_{\epsilon}(t)\,dt
    = \frac{\pi}{\epsilon}.
  \]
  So at least one of the nonnegative numbers $c_{k}F_{\epsilon}(a_{k})$ is
  positive. Since every cosine $\cos(\xi_{0}a_{k} + \eta)$ is positive, we
  obtain
  \[
    \sum_{k}c_{k}\cos(\xi_{0}a_{k} + \eta)F_{\epsilon}(a_{k}) > 0.
  \]

  The second function is $\cos(\xi_{0}z + \eta)F_{\epsilon}(z)$. It is a
  linear combination of $F_{\epsilon}(z)e^{i\xi_{0}z}$ and
  $F_{\epsilon}(z)e^{-i\xi_{0}z}$, so it satisfies \eqref{eqn:decay} with
  $a = \xi_{0} + 2\epsilon$. Its integral over $\R$ is $0$ by
  \eqref{eqn:frequency}, because $\xi_{0} > 2\epsilon$. Since the last sum
  is positive and the weights are exact on $\E_{\tau}$, this function does
  not belong to $\E_{\tau}$. Hence $\tau \leq \xi_{0} + 2\epsilon$.
  Letting $\epsilon \to 0$, we obtain $\tau \leq \xi_{0}$. This proves the
  first statement.

  Now let $Q$ be admissible for $P$. If $d(P + iQ) > 0$, then the weights
  of $Q$ are exact on $\E_{2d(P + iQ)}$ by Theorem~\ref{thm:criterion},
  and the first statement gives $2d(P + iQ) \leq \xi_{0}$. This proves the
  corollary.
\end{proof}

For example, at the zeros of $\cos(z)\cos(z + \theta)$ in
Example~\ref{ex:sharp} we have
$\cos(2a_{k} + \theta + \pi) = \cos(\theta) > 0$. So the corollary gives a
second proof that $d_{\max}(P) \leq 1$. Also,
Corollary~\ref{cor:progression}, applied to the zeros of $\cos(z)$, gives
$d_{\max}(P) \geq 1$.

\section{Sampling at the zeros of the real part}
\label{sec:quadraturesampling}

A quadrature formula for all the functions in $\E_{2\lambda}$ has a
consequence for functions of half the bandwidth. If $H$ belongs to a
suitable class of entire functions, then the function $HH^{*}$ takes the
values $|H(t)|^{2}$ on the real axis. So applying the quadrature formula
to this product should give the squared norm of $H$ from its values at the
zeros of $P$. In this section we first make this observation precise and
show that the norm identity alone recovers the partner. Then we relate the
weights to the theory of de Branges and to the theory of sampling
sequences. Finally, we study the gaps between the nodes of positive
weight.

\subsection{The Paley-Wiener identity} \label{subsec:paleywiener}

For $\lambda > 0$ the \textit{Paley-Wiener space} $\PW_{\lambda}$ of
\textit{bandwidth} $\lambda$ consists of the functions
\[
  H(z) = \int_{-\lambda}^{\lambda}g(\xi)e^{i\xi z}\,d\xi
  \quad\text{where}\quad g \in L^{2}([-\lambda,\lambda]).
\]
We call $g$ the \textit{density} of $H$. The norm of $H$ is
$\|H\|_{2} = \bigl(\int_{\R}|H(t)|^{2}\,dt\bigr)^{1/2}$. By Plancherel's
theorem this norm is $\sqrt{2\pi}\,\|g\|_{2}$ in our
convention~\cite[Thm.~9.13, p.~186]{Rudin1987}. The following proposition
says that exactness on $\E_{2\lambda}$ is the same as a norm identity for
the functions in $\PW_{\lambda}$.

\begin{proposition} \label{prop:paleywiener}
  Let $\lambda > 0$. Weights $c_{k}$ are exact on $\E_{2\lambda}$ if and
  only if
  \begin{equation} \label{eqn:pwidentity}
    \sum_{k}c_{k}|H(a_{k})|^{2} = \int_{\R}|H(t)|^{2}\,dt
    \quad\text{for all } H \in \PW_{\lambda}.
  \end{equation}
\end{proposition}

For positive tempered measures
Gabardo~\cite[Lem.~3.1, pp.~200--201]{Gabardo1993} gives an equivalent
formulation of the norm identity in terms of distributions. In Gabardo's
normalization the inverse Fourier transform of the measure equals the
Dirac mass at the origin on $(-R,R)$, where $R = \lambda/\pi$. We prove
the equivalence with exactness on $\E_{2\lambda}$ directly.

\begin{proof}[Proof of Proposition~\ref{prop:paleywiener}]
  Suppose first that the weights are exact on $\E_{2\lambda}$. If the
  density $g$ of $H$ is infinitely differentiable and its support is a
  compact subset of $(-\lambda,\lambda)$, then integration by parts shows
  that $HH^{*} \in \E_{2\lambda}$. Since $H(t)H^{*}(t) = |H(t)|^{2}$ for
  real $t$, we obtain the identity \eqref{eqn:pwidentity} for $H$. The
  densities of this kind are dense in $L^{2}([-\lambda,\lambda])$. So the
  map $H \mapsto (\sqrt{c_{k}}H(a_{k}))_{k}$, which preserves the norms of
  these functions $H$, extends to an isometry from $\PW_{\lambda}$ into
  $\ell^{2}$. The extension is given by the same formula, because
  $|H(t)| \leq \sqrt{2\lambda}\,\|g\|_{2}$ for real $t$ by the
  Cauchy-Schwarz inequality. This proves \eqref{eqn:pwidentity} for every
  $H \in \PW_{\lambda}$.

  Conversely, suppose that the weights satisfy \eqref{eqn:pwidentity}. In
  the proof of Lemma~\ref{lem:exactM} we used the exactness of the weights
  only for the function $F$ there, which is a product of two shifted sinc
  functions with $0 < \sigma < \lambda$ and $\im z > 0$. For real $t$ we
  have $F(t) = |H(t)|^{2}$, where
  \[
    H(t) = \frac{\sin(\sigma(t - z))}{t - z}
    = \frac{1}{2}\int_{-\sigma}^{\sigma}e^{-i\xi z}e^{i\xi t}\,d\xi.
  \]
  This function belongs to $\PW_{\lambda}$, because we can extend its
  density by zero to $[-\lambda,\lambda]$. Thus the conclusion of the
  lemma holds, and there is a partner $Q$ of $P$ with these weights for
  which the defect of $P + iQ$ is at least $\lambda$. By
  Theorem~\ref{thm:criterion} the weights are exact on $\E_{2\lambda}$.
  This proves the proposition.
\end{proof}

In particular, when $d_{\max}(P) > 0$, the largest $\lambda$ for which
some choice of weights satisfies \eqref{eqn:pwidentity} is $d_{\max}(P)$.
At this bandwidth every system of weights that satisfies
\eqref{eqn:pwidentity} determines a maximizing partner, and every
maximizing partner gives such weights. The factor of two in
Corollary~\ref{cor:maximizers} comes from passing from $H$ to $HH^{*}$.

\subsection{Two choices of a de Branges space}

There are two ways in which the weights arise in the theory of de Branges.
In the first, the space is determined by the desired defect $\lambda$. In
the second, the space depends on the particular partner $Q$. But first we
need to recall the definition of these spaces.

De Branges considers entire functions $E$ such that
$|E(x - iy)| < |E(x + iy)|$ for $y > 0$ and writes $E = A - iB$ with real
entire functions $A$ and $B$. For the functions $E$ without real zeros
used here, the associated Hilbert space, which we call the space of $E$,
consists of the entire functions $F$ for which both $F/E$ and $F^{*}/E$
belong to the Hardy space $H^{2}$ of the upper half-plane. Thus the two
quotients are analytic there and satisfy
\[
  \sup_{v > 0}\int_{\R}
    \frac{|F(u + iv)|^{2} + |F^{*}(u + iv)|^{2}}{|E(u + iv)|^{2}}\,du < \infty.
\]
The norm of $F$ is
$\bigl(\int_{\R}|F(t)/E(t)|^{2}\,dt\bigr)^{1/2}$~\cite[p.~793]{OrtegaCerdaSeip2002}.

For the first choice we take $E(z) = e^{-i\lambda z}$. Then the space of
$E$ is $\PW_{\lambda}$ with its usual norm~\cite[p.~50]{deBranges1968}.
The following theorem of de
Branges~\cite[Thm.~V.A, eq.~(7), p.~261]{deBranges1960} relates the norm
identity \eqref{eqn:pwidentity} to the quotient $Q/P$.

\begin{proposition}[de Branges] \label{prop:db}
  Let $\lambda > 0$, and let $\mu$ be a nonnegative Borel measure on $\R$
  with $\int_{\R}(1 + t^{2})^{-1}\,d\mu(t) < \infty$. Then
  \[
    \int_{\R}|H(t)|^{2}\,d\mu(t) = \int_{\R}|H(t)|^{2}\,dt
    \quad\text{for every } H \in \PW_{\lambda}
  \]
  if and only if there is a function $W$, analytic in the open upper
  half-plane and satisfying $|W(z)| \leq 1$ there, such that
  \[
    \frac{1}{\pi}\int_{\R}\frac{y\,d\mu(t)}{(t - x)^{2} + y^{2}}
    = \re\frac{1 + e^{2i\lambda z}W(z)}{1 - e^{2i\lambda z}W(z)}
    \quad\text{for } y > 0.
  \]
\end{proposition}

Suppose first that the measure $\mu = \sum_{k}c_{k}\delta_{a_{k}}$
satisfies \eqref{eqn:pwidentity}. If we take $p = 0$ in \eqref{eqn:M},
then the left side of the last formula in the proposition is $\im M(z)$.
The right side is the imaginary part of
\[
  i\,\frac{1 + e^{2i\lambda z}W(z)}{1 - e^{2i\lambda z}W(z)}.
\]
Therefore, the two analytic functions differ by a real constant. Choosing
$q$ in \eqref{eqn:M} so that the functions are equal gives
\[
  \frac{M(z) - i}{M(z) + i} = e^{2i\lambda z}W(z).
\]
Since $|W(z)| \leq 1$ for $y > 0$, this equation gives \eqref{eqn:disk},
so $PM$ is a partner of $P$ with defect at least $\lambda$ by
Lemma~\ref{lem:disk}. The equation also shows that $M(iy) \to i$ as
$y \to \infty$, which determines $q$. Conversely, suppose that $Q$ gives
defect at least $\lambda$. Then $p = 0$ by Corollary~\ref{cor:first}(b).
For $y > 0$ the product of $e^{-2i\lambda z}$ and the quotient
$(M(z) - i)/(M(z) + i)$ is analytic, and it is bounded by $1$ by
\eqref{eqn:disk}. So this product is a function $W$ of the required kind.
Thus Proposition~\ref{prop:db} gives another proof of the correspondence
between the weights that satisfy \eqref{eqn:pwidentity} and the partners
$Q$ with $d(P + iQ) \geq \lambda$.

For the second choice, let $Q$ be admissible for $P$, and suppose that
$M = Q/P$ is not constant and that $P + iQ$ has no real zeros. We take
$E = P - iQ$. By \eqref{eqn:difference} and \eqref{eqn:imM}, we have
$|E(x - iy)| < |E(x + iy)|$ for $y > 0$, and here $A = P$ and $B = Q$. A
\textit{phase function} of $E$ is a continuous real function $\varphi$ on
$\R$ such that $E(x)e^{i\varphi(x)}$ is real for every real $x$. By
Problem~48 of de Branges~\cite[p.~54]{deBranges1968}, we have
$\varphi'(x) > 0$ for every real $x$. For $E = P - iQ$ we have
$\varphi(x) = \arctan(M(x))$ modulo $\pi$ at the real points $x$ with
$P(x) \neq 0$, and the zeros $a_{k}$ of $P$ are the points where
$\varphi(x)$ is congruent to $\pi/2$ modulo $\pi$.

With this choice of $E$ and $\alpha = \pi/2$, the quotient in Problem~89
of de Branges~\cite[p.~88]{deBranges1968} is $-iM(z)$. Thus the formula in
that problem becomes
\[
  \im M(z) = py + \sum_{k}\frac{1}{\varphi'(a_{k})}\,
    \frac{y}{(x - a_{k})^{2} + y^{2}} \quad\text{for } y > 0
\]
with a number $p \geq 0$. Comparison with \eqref{eqn:imM} shows that this
is the same number $p$ and that
\[
  c_{k} = \frac{\pi}{\varphi'(a_{k})}.
\]
The same relation follows from \eqref{eqn:M} and from the first equality
in \eqref{eqn:phase}.

Thus the weights of $Q$ are the numbers $\pi/\varphi'(a_{k})$ of the
quadrature formula of de Branges~\cite[Thm.~22, p.~55]{deBranges1968}.
That theorem states that
\[
  \int_{\R}\Bigl|\frac{F(t)}{E(t)}\Bigr|^{2}\,dt
  = \sum_{k}\Bigl|\frac{F(a_{k})}{E(a_{k})}\Bigr|^{2}
    \frac{\pi}{\varphi'(a_{k})}
\]
for every function $F$ in the space of $E$, provided that $P$ does not
belong to this space. For $\alpha = \pi/2$ the function
$e^{i\alpha}E - e^{-i\alpha}E^{*}$ is $2iP$. Thus, by Problem~89, $P$
belongs to the space of $E$ if and only if $p > 0$. Therefore, the
condition on $P$ in the quadrature formula is equivalent to $p = 0$.

The assumption that $P + iQ$ has no real zeros is relevant even when the
defect is positive. In Example~\ref{ex:sinc}, $P$ and $Q$ both vanish at
the nonzero even multiples of $\pi$. At these points $Q/P$ is analytic and
the corresponding weight is $0$. The residue formula of
Corollary~\ref{cor:weights}(a) includes these points directly.

\subsection{Sampling sequences and weighted tight frames}

The identity \eqref{eqn:pwidentity} is an equality of norms. In the usual
sampling problem we ask instead for upper and lower bounds by positive
multiples of the squared norm. A sequence of real numbers is called a
\textit{sampling sequence} for $\PW_{\lambda}$ if there are positive
constants $A$ and $B$ such that for every $H \in \PW_{\lambda}$ the sum of
the numbers $|H(t)|^{2}$ over the terms $t$ of the sequence lies between
$A\|H\|_{2}^{2}$ and $B\|H\|_{2}^{2}$. The sequence is called
\textit{separated} if its terms are distinct and the distances between
them have a positive lower bound. The representation \eqref{eqn:bcrep}
also occurs in the sampling problem.

Ortega-Cerd\`a and Seip use the class of entire functions $E$ without
zeros in the open upper half-plane that satisfy $|E(z)| \geq |E(\bar{z})|$
for $y > 0$~\cite[p.~793]{OrtegaCerdaSeip2002}. This convention permits
real zeros and also permits equality. Their
Theorem~1~\cite[p.~795]{OrtegaCerdaSeip2002} says that a separated real
sequence is a sampling sequence for the Paley-Wiener space of bandwidth
$\pi$ if and only if it is the zero sequence of $EF + E^{*}F^{*}$, where
$E$ and $F$ belong to this class and the space of $E$ is the Paley-Wiener
space with an equivalent norm. Ortega-Cerd\`a and Seip consider two such
spaces to be equal when they contain the same functions and have
equivalent norms~\cite[p.~794]{OrtegaCerdaSeip2002}.

Suppose that $\lambda > 0$ in \eqref{eqn:bcrep}. Let
$E(z) = e^{-i\lambda z}$ and $F = h^{*}$. Then $EF + E^{*}F^{*} = P$, and
the space of $E$ is $\PW_{\lambda}$ with its usual norm.
Proposition~\ref{prop:levin} applied to $h$ gives the required inequality
for $F$ and shows that $F$ has no zeros in the open upper half-plane. If
the zeros of $P$ are simple and separated, then we can apply the theorem
of Ortega-Cerd\`a and Seip. Replacing $z$ by $\pi z/\lambda$ changes the
bandwidth to $\pi$ and the nodes to $\lambda a_{k}/\pi$. If the distinct
zeros are separated but some are multiple, then we let $P_{1}$ have the
same zeros, each with multiplicity $1$, as in the discussion following
Theorem~\ref{thm:multiplicities}. By that theorem and
Lemma~\ref{lem:representation}, $P_{1}$ has a representation
\eqref{eqn:bcrep} with the same $\lambda$, so we can apply the sampling
theorem to $P_{1}$. However, in the problem considered here the gaps may
have infimum $0$ even when they are bounded above.

In the proof of their theorem, Ortega-Cerd\`a and Seip pass from the
theorem of de Branges to a meromorphic function with poles at the nodes.
They cancel the poles by multiplying by an entire function that vanishes
at the nodes~\cite[pp.~795--796]{OrtegaCerdaSeip2002}. In
Lemma~\ref{lem:exactM} the prescribed function $P$ cancels the poles.

Gabardo~\cite[pp.~197--201]{Gabardo1993} studies the measures
$\mu = \sum_{k}c_{k}\delta_{a_{k}}$ with $c_{k} > 0$ that satisfy
\eqref{eqn:pwidentity}. In Gabardo's terminology the corresponding
exponential functions, multiplied by $\sqrt{c_{k}}$, form a weighted tight
frame on an interval.

For example, suppose that $\lambda > 0$ in \eqref{eqn:bcrep} and that $h$
is a polynomial of degree $m \geq 1$ without real zeros. Writing
$2h = U - iV$ with real polynomials $U$ and $V$ gives
\[
  P(z) = U(z)\cos(\lambda z) + V(z)\sin(\lambda z).
\]
The polynomials $U$ and $V$ have no common zero, since the zeros of $h$
lie in the open upper half-plane. Also $|h(z)| < |h^{*}(z)|$ for $y > 0$
by comparison of the linear factors. It follows that $\im(U(z)/V(z)) > 0$
for $y > 0$. By Proposition~\ref{prop:chebotarev} the poles of $U/V$ are
real and simple. Since $\max\{\deg(U),\deg(V)\} = m$ and the polynomials
$U$ and $V$ are relatively prime, the partial fraction expansion of $U/V$
has either $m$ poles and zero linear coefficient or $m - 1$ poles and
positive linear coefficient. Thus $U/V$ belongs to Gabardo's class
$\mathcal{R}_{m}$~\cite[p.~214, following (6.1)]{Gabardo1993}.

Now we take the weights of the partner $Q$ for which $P + iQ$ is the
function $\omega(z) = 2h(z)e^{i\lambda z}$. The derivative of the argument
of $\omega$ on the real axis gives
\[
  c_{k} = \frac{\pi}{\lambda + \im\bigl(h'(a_{k})/h(a_{k})\bigr)}.
\]
These weights are positive. Let $\mu = \sum_{k}c_{k}\delta_{a_{k}}$. Then
the range of $H \mapsto (H(a_{k}))_{k}$ from $\PW_{\lambda}$ to
$L^{2}(\mu)$ has codimension $m$ by
Gabardo~\cite[Prop.~6.3, p.~221, and Thm.~7.5, p.~228]{Gabardo1993}. In
Gabardo's notation $R = \lambda/\pi$ and $S = U + iV = 2h^{*}$.
Example~\ref{ex:onezero} gives the case $m = 1$.

\subsection{Gaps between nodes of positive weight}

A zero of $P$ at which the weight is $0$ contributes nothing to the
sampling identity. In this subsection we study how far apart two
consecutive nodes of positive weight can be. The following proposition is
a case of a result of de Branges~\cite[Prob.~92, p.~90]{deBranges1968}.

\begin{proposition} \label{prop:nodegap}
  Let $\lambda > 0$, and let $\mu$ be a nonnegative Borel measure on $\R$
  that satisfies the norm identity of Proposition~\ref{prop:db}. If $\mu$
  has no mass in an open interval $(s_{1},s_{2})$, then
  $s_{2} - s_{1} \leq \pi/\lambda$.
\end{proposition}

For $E(z) = e^{-i\lambda z}$ and such a measure $\mu$, de Branges states
as an exercise that a phase function $\varphi$ of $E$ satisfies
$\varphi(s_{2}) - \varphi(s_{1}) \leq \pi$. We can take
$\varphi(x) = \lambda x$, and this gives the proposition. We also give a
direct proof, which shows why the length $\pi/\lambda$ occurs. In this
proof we apply the norm identity to two translates of the same function.

\begin{proof}[Proof of Proposition~\ref{prop:nodegap}]
  For real $a$ let
  \[
    K_{a}(z) = \frac{\sin\bigl(\lambda(z - a)\bigr)}{z - a},
  \]
  where $K_{a}(a) = \lambda$ by continuity. The density of $K_{a}$ in
  $\PW_{\lambda}$ is $e^{-ia\xi}/2$ on $[-\lambda,\lambda]$. Let $u$ and
  $v$ be real numbers with $v - u = \pi/\lambda$. We will show that $\mu$
  has positive mass in the interval $[u,v]$. By polarization of the norm
  identity in Proposition~\ref{prop:db} and by Plancherel's theorem,
  \[
    \int_{\R} K_{u}(t)K_{v}(t)\,d\mu(t)
      = \frac{\pi}{2}\int_{-\lambda}^{\lambda}e^{i(v - u)\xi}\,d\xi = 0.
  \]
  For $t$ outside $[u,v]$ we have
  \[
    K_{u}(t)K_{v}(t)
      = -\frac{\sin^{2}\bigl(\lambda(t - u)\bigr)}{(t - u)(t - v)}
      \leq 0,
  \]
  with strict inequality wherever $K_{u}(t) \neq 0$. By the norm identity,
  \[
    \int_{\R}|K_{u}(t)|^{2}\,d\mu(t) = \pi\lambda > 0.
  \]
  If $K_{u}$ vanishes almost everywhere outside $[u,v]$ with respect to
  $\mu$, then the last equation shows that $\mu$ has positive mass in
  $[u,v]$. Otherwise, the integral of $K_{u}K_{v}$ over the complement of
  $[u,v]$ is negative. Since the integral over $\R$ is $0$, the integral
  over $[u,v]$ is positive, and again $\mu$ has positive mass in $[u,v]$.

  Now suppose that $\mu$ has no mass in $(s_{1},s_{2})$, and let
  $u > s_{1}$. Since the interval $[u,u + \pi/\lambda]$ has positive mass,
  it is not contained in $(s_{1},s_{2})$, and so
  $s_{2} \leq u + \pi/\lambda$. Letting $u \to s_{1}$, we obtain
  $s_{2} - s_{1} \leq \pi/\lambda$. This proves the proposition.
\end{proof}

The proposition gives another proof of the upper bound in
Theorem~\ref{thm:largest}(a). If $Q$ is a partner of $P$ and
$\lambda = d(P + iQ) > 0$, then by Theorem~\ref{thm:criterion} and
Proposition~\ref{prop:paleywiener} the measure
$\mu = \sum_{k}c_{k}\delta_{a_{k}}$ satisfies the norm identity. It has no
mass in an interval without zeros of $P$, and so $L_{P} \leq \pi/\lambda$.

For $\mu = \sum_{k}c_{k}\delta_{a_{k}}$ the proposition bounds the gaps
between nodes of positive weight, including those gaps that contain zeros
of $P$ at which the weight is $0$. In Example~\ref{ex:sinc} the odd
multiples of $\pi$ suffice for $\PW_{1/2}$. They have spacing $2\pi$ even
though the zeros of $P$ outside the central gap are spaced $\pi$ apart. So
equality holds in the proposition for the weights of that example. If we
omit one odd multiple of $\pi$ and use only the remaining odd multiples,
then we create a gap of length $4\pi$, and the proposition gives
$\lambda \leq 1/4$. So no choice of weights on this smaller set can give
the norm identity for $\PW_{1/2}$. Thus even when we can discard many
zeros of $P$ at the outset, each of the remaining samples may be
indispensable at the largest bandwidth.

In the periodic case the equations for the moments in
Theorem~\ref{thm:periodic} allow some of the weights to be $0$. If we omit
those nodes and divide the other weights by $T$, then we obtain a positive
quadrature formula for normalized arc length on the circle.
Peherstorfer~\cite[Thm.~3.1(a), eq.~(29), p.~1691]{Peherstorfer2011}
characterizes the sets of nodes that admit such weights. Even when a set
admits such weights, not every choice of positive weights on it gives such
a formula. For example, two antipodal nodes admit a formula of degree $1$,
but their first moment vanishes only for equal weights.

In Example~\ref{ex:three} with $a = 3/2$, the node $2L$ has weight $0$.
The progressions through the other two nodes give all the poles of the
cotangent sum, but $2L$ is still a zero of $P$. Since the cotangent sum in
Theorem~\ref{thm:periodic} is multiplied by the full function $P$, this
point is also a zero of $Q$. This is one reason for distinguishing the
prescribed zeros from the support of a quadrature formula.

\section{Questions for further study} \label{sec:questions}

When $d_{\max}(P) > 0$, Corollary~\ref{cor:maximizers} characterizes the
optimal weights. However, our proof that a maximizing partner exists
passes to a subsequence and gives no formula for the weights.
Theorem~\ref{thm:periodic} gives a finite procedure for periodic zero
sets. If the zero set contains an arithmetic progression, then
Corollary~\ref{cor:progression} gives an explicit partner and a lower
bound for the largest defect. We conclude with three questions about the
maximizing partners.

\begin{question} \label{que:unique}
  Let $P \in \LP$, and suppose that $d_{\max}(P) > 0$. What necessary and
  sufficient conditions on the locations of the distinct zeros of $P$
  ensure that there is exactly one admissible function $Q$ for which
  $d(P + iQ) = d_{\max}(P)$?
\end{question}

Example~\ref{ex:sharp} shows that the maximizing partner need not be
unique. When $d_{\max}(P) > 0$ and more than one partner attains the
maximum, we would like to have a reason to prefer one of them. Our
quadrature formula suggests a criterion. For a maximizing partner $Q$ let
$c_{k}(Q)$ denote the weight of $Q$ at the distinct zero $a_{k}$ of $P$.
By Theorem~\ref{thm:criterion}, these weights are exact on
$\E_{2d_{\max}(P)}$. Thus they satisfy the Paley-Wiener identity
\eqref{eqn:pwidentity} with $\lambda = d_{\max}(P)$ by
Proposition~\ref{prop:paleywiener}. If we omit the sample at $a_{k}$ from
this identity, then we lose the term $c_{k}(Q)|H(a_{k})|^{2}$. If
$H \in \PW_{d_{\max}(P)}$ has density $g$, then the Cauchy-Schwarz
inequality and Plancherel's theorem give
\[
  |H(a_{k})|^{2} \leq 2d_{\max}(P)\|g\|_{2}^{2}
    = \frac{d_{\max}(P)}{\pi}\|H\|_{2}^{2}.
\]
Equality holds for
\[
  H(z) = \frac{\sin\bigl(d_{\max}(P)(z - a_{k})\bigr)}{z - a_{k}},
\]
whose density is $e^{-i\xi a_{k}}/2$ on $[-d_{\max}(P),d_{\max}(P)]$. By
continuity $H(a_{k}) = d_{\max}(P)$. Thus for functions of norm $1$ the
largest possible loss at $a_{k}$ is $d_{\max}(P)c_{k}(Q)/\pi$. To make the
largest loss from omitting one sample as small as possible, we minimize
the supremum of the weights.

\begin{question} \label{que:minmax}
  Suppose that more than one admissible function $Q$ attains
  $d_{\max}(P) > 0$. For which zero sets is there exactly one maximizing
  partner that minimizes $\sup_{k}c_{k}(Q)$? When there is exactly one,
  can it be characterized directly in terms of $P$?
\end{question}

In the following example this criterion selects a particularly simple
partner.

\begin{example}[Two progressions] \label{ex:minmax}
  Let
  \[
    P(z) = \cos(z)\cos(z + \theta) \quad\text{with } 0 < \theta < \pi/2.
  \]
  In Example~\ref{ex:sharp} we showed that $d_{\max}(P) = 1$ and that
  $m = 0$ in Theorem~\ref{thm:periodic} for the period $\pi$. The distinct
  zeros of $P$ in $[0, \pi)$ are $a_{0} = \pi/2 - \theta$ and
  $a_{1} = \pi/2$. Since $m = 0$, the theorem gives a maximizing partner
  $Q$ for every pair of nonnegative numbers $c_{0}$ and $c_{1}$ with
  $c_{0} + c_{1} = \pi$. By the residue formula of
  Corollary~\ref{cor:weights}(a), this partner has weight $c_{0}$ at every
  zero of $\cos(z + \theta)$ and weight $c_{1}$ at every zero of
  $\cos(z)$. For $c_{0} = 0$ and for $c_{1} = 0$ the quotient $Q/P$ is
  $\tan(z)$ and $\tan(z + \theta)$, respectively, as in
  Corollary~\ref{cor:progression}. Taking $c_{0} = c_{1} = \pi/2$ gives
  weight $\pi/2$ at every zero, and the formula of the theorem becomes
  \[
    Q(z) = \frac{P(z)}{2}\bigl(\tan(z) + \tan(z + \theta)\bigr)
    = -\frac{1}{2}P'(z).
  \]

  We will show that this $Q$ is the unique maximizing partner that
  minimizes $\sup_{k}c_{k}(Q)$, even when nonperiodic weights are allowed.
  Suppose that a system of maximizing weights satisfies $c_{k} \leq \pi/2$
  at every zero. Subtracting its identity \eqref{eqn:pwidentity} from the
  identity for the constant weights gives
  \[
    \sum_{k}\Bigl(\frac{\pi}{2} - c_{k}\Bigr)|H(a_{k})|^{2} = 0
    \quad\text{for every } H \in \PW_{1}.
  \]
  Every term is nonnegative, so every term is $0$. For each $j$, we take
  $H(z) = \sin(z - a_{j})/(z - a_{j})$, whose value at $a_{j}$ is $1$, and
  we obtain $c_{j} = \pi/2$. Thus all the weights are equal to $\pi/2$,
  and Corollary~\ref{cor:maximizers} shows that they determine the same
  $Q$.

  If the weights are supported on just one of the two progressions, then
  the largest possible loss of squared norm from omitting a single sample
  is $1$. For $Q = -P'/2$ it is $1/2$. The two progressions together do
  not increase the largest defect in this example. However, using both of
  them makes a difference if one of the samples is lost.
\end{example}

The argument in the example is general. Suppose that $d_{\max}(P) > 0$. If
a maximizing partner of $P$ has the same weight at every distinct zero of
$P$, then it is the unique maximizing partner that minimizes
$\sup_{k}c_{k}(Q)$.

The last question concerns zero sets that are not periodic.

\begin{question} \label{que:weights}
  For a general nonperiodic zero set with bounded gaps, can we determine
  $d_{\max}(P)$ and a system of maximizing weights directly from the
  locations of the distinct zeros, by an explicit formula or a convergent
  procedure?
\end{question}

\section*{Use of Artificial Intelligence}
The author formulated the problems studied in this paper, developed the 
main ideas, determined the results to be proved and the direction of the
arguments, and decided on the content and organization of the paper. 
ChatGPT (OpenAI) and Claude (Anthropic) were used as assistants under 
the author's direction to search the literature, suggest related ideas,
simplify several proofs, help draft and revise the text, and find errors.
ChatGPT also wrote the Lean formalization. The author critically 
evaluated and revised the material produced with these tools and
takes full responsibility for the contents of the paper.


\begin{thebibliography}{99}

\bibitem{Ahlfors1979}
Lars V. Ahlfors, \emph{Complex analysis}, third ed., McGraw-Hill, New
York, 1979.

\bibitem{BleeckerCsordas2001}
David Bleecker and George Csordas, \emph{Hermite expansions and the
distribution of zeros of entire functions}, Acta Sci. Math. (Szeged)
\textbf{67} (2001), 177--196.

\bibitem{BrandenChasse2017}
Petter Br\"and\'en and Matthew Chasse, \emph{Classification theorems for
operators preserving zeros in a strip}, J. Anal. Math. \textbf{132}
(2017), 177--215.

\bibitem{Caratheodory1907}
Constantin Carath\'eodory, \emph{\"Uber den Variabilit\"atsbereich der
Koeffizienten von Potenzreihen, die gegebene Werte nicht annehmen}, Math.
Ann. \textbf{64} (1907), 95--115.

\bibitem{Cardon2015}
David A. Cardon, \emph{Complex zero strip decreasing operators}, J. Math.
Anal. Appl. \textbf{426} (2015), 406--422.

\bibitem{CarneiroChirreMilinovich2019}
Emanuel Carneiro, Andr\'es Chirre, and Micah B. Milinovich,
\emph{Bandlimited approximations and estimates for the Riemann
zeta-function}, Publ. Mat. \textbf{63} (2019), 601--661.

\bibitem{deBranges1960}
Louis de Branges, \emph{Some Hilbert spaces of entire functions}, Trans.
Amer. Math. Soc. \textbf{96} (1960), 259--295.

\bibitem{deBranges1968}
Louis de Branges, \emph{Hilbert spaces of entire functions},
Prentice-Hall, Englewood Cliffs, NJ, 1968.

\bibitem{deBruijn1950}
Nicolaas Govert de Bruijn, \emph{The roots of trigonometric integrals},
Duke Math. J. \textbf{17} (1950), 197--226.

\bibitem{Euler1748}
Leonhard Euler, \emph{Introductio in analysin infinitorum}, vol.~I,
Marc-Michel Bousquet et Cie, Lausanne, 1748.

\bibitem{Gabardo1993}
Jean-Pierre Gabardo, \emph{Weighted tight frames of exponentials on a
finite interval}, Monatsh. Math. \textbf{116} (1993), 197--229.

\bibitem{Kunis2026}
Stefan Kunis, \emph{Positive quadrature and mobile sampling of
multivariate trigonometric polynomials},
\href{https://arxiv.org/abs/2608.11915}{arXiv:2608.11915} (2026).

\bibitem{Levin1980}
Boris Ja. Levin, \emph{Distribution of zeros of entire functions}, revised
ed., Translations of Mathematical Monographs, vol.~5, American
Mathematical Society, Providence, RI, 1980.

\bibitem{Levin1996}
Boris Ya. Levin, \emph{Lectures on entire functions}, in collaboration
with Yurii Lyubarskii, Mikhail Sodin, and Vadim Tkachenko, Translations of
Mathematical Monographs, vol.~150, American Mathematical Society,
Providence, RI, 1996.

\bibitem{MhaskarNarcowichWard2001}
Hrushikesh N. Mhaskar, Francis J. Narcowich, and Joseph D. Ward,
\emph{Spherical Marcinkiewicz-Zygmund inequalities and positive
quadrature}, Math. Comp. \textbf{70} (2001), 1113--1130. Corrigendum,
Math. Comp. \textbf{71} (2002), 453--454.

\bibitem{OrtegaCerdaSeip2002}
Joaquim Ortega-Cerd\`a and Kristian Seip, \emph{Fourier frames}, Ann. of
Math. (2) \textbf{155} (2002), 789--806.

\bibitem{Peherstorfer2011}
Franz Peherstorfer, \emph{Positive trigonometric quadrature formulas and
quadrature on the unit circle}, Math. Comp. \textbf{80} (2011),
1685--1701.

\bibitem{Polya1926}
George P\'olya, \emph{Bemerkung \"uber die Integraldarstellung der
Riemannschen $\xi$-Funktion}, Acta Math. \textbf{48} (1926), 305--317.

\bibitem{Reimer2003}
Manfred Reimer, \emph{Multivariate polynomial approximation},
International Series of Numerical Mathematics, vol.~144, Birkh\"auser,
Basel, 2003.

\bibitem{Rudin1987}
Walter Rudin, \emph{Real and complex analysis}, third ed., McGraw-Hill,
New York, 1987.

\bibitem{Schmudgen2017}
Konrad Schm\"udgen, \emph{The moment problem}, Graduate Texts in
Mathematics, vol.~277, Springer, Cham, 2017.

\end{thebibliography}
\end{document}